\documentclass[11pt,reqno]{amsart}
\usepackage[T1]{fontenc}
\usepackage{lmodern,amsmath,amssymb}
\usepackage[a4paper,hcentering,textwidth=154mm,textheight=245mm,headheight=14pt,headsep=13pt]{geometry}
\usepackage{microtype,booktabs,enumitem,xcolor}
\DeclareMicrotypeSet*[expansion]{latintext}{encoding=T1,family={rm*,sf*}}
\usepackage{tikz}
\usetikzlibrary{arrows.meta}
\usepackage[hidelinks,bookmarksnumbered=true,pdfencoding=auto]{hyperref}
\usepackage{bookmark}
\definecolor{link}{HTML}{1D5266}
\definecolor{muted}{HTML}{495F68}
\hypersetup{
  pdftitle={A Calabi--Yau threefold with a smooth effective SO(3) action},
  pdfauthor={Ce Shen},
  pdfkeywords={Calabi--Yau threefolds, smooth group actions, flops,
    equivariant cohomology, relative Jacobians}}
\setlist{topsep=4pt,itemsep=3pt}
\allowdisplaybreaks[2]
\newtheorem{result}{Theorem}

\newtheorem{thm}{Theorem}[section]
\newtheorem{prop}[thm]{Proposition}
\newtheorem{lem}[thm]{Lemma}
\newtheorem{cor}[thm]{Corollary}
\theoremstyle{remark}
\newtheorem{rem}[thm]{Remark}
\newtheorem{example}[thm]{Example}
\newcommand{\PP}{\mathbb P}
\newcommand{\Z}{\mathbb Z}
\newcommand{\Q}{\mathbb Q}
\newcommand{\R}{\mathbb R}
\newcommand{\C}{\mathbb C}
\newcommand{\F}{\mathbb F}
\newcommand{\OO}{\mathcal O}
\newcommand{\JJ}{\mathcal J}
\newcommand{\VV}{\mathcal V}
\newcommand{\SU}{\mathrm{SU}}
\newcommand{\SO}{\mathrm{SO}}
\newcommand{\Pic}{\operatorname{Pic}}
\newcommand{\Jac}{\operatorname{Jac}}
\newcommand{\Lie}{\operatorname{Lie}}
\newcommand{\disc}{\operatorname{disc}}
\newcommand{\Ext}{\operatorname{Ext}}
\newcommand{\Hom}{\operatorname{Hom}}
\newcommand{\PD}{\operatorname{PD}}

\newcommand{\im}{\operatorname{im}}

\newcommand{\Gal}{\operatorname{Gal}}

\newcommand{\arx}[1]{\href{https://arxiv.org/abs/#1}{arXiv~#1}}
\newcommand{\Sp}{\operatorname{Sp}}
\newcommand{\Aut}{\operatorname{Aut}}
\newcommand{\Sym}{\operatorname{Sym}}

\title[A Calabi--Yau threefold with an SO(3) action]
  {A Calabi--Yau threefold with\\ a smooth effective SO(3) action}
\author{Ce Shen}
\address{Beijing Institute of Mathematical Sciences and Applications (BIMSA)\\
  Huairou District, Beijing 101408, China}
\email{\href{mailto:shence@bimsa.cn}{shence@bimsa.cn}}
\date{December 25, 2026}

\begin{document}
\begin{abstract}
Can a closed manifold admitting a Ricci-flat metric support an
effective smooth action of a compact connected nonabelian Lie group?
We construct a simply connected smooth projective Calabi--Yau
threefold \(X\) of full holonomy \(\SU(3)\) with an effective smooth
\(\SO(3)\) action. Every Ricci-flat metric on \(X\) has finite
isometry group.

Up to isomorphism, the only nontrivial compact connected Lie
groups acting smoothly and effectively on \(X\) are \(S^1\) and
\(\SO(3)\). After a single ordinary flop only \(S^1\) remains.
Both threefolds have \(h^{1,1}=h^{2,1}=2\) and admit semifree
circle actions with diffeomorphic fixed sets.

Equivariant surgery gives the action on a smooth six-manifold.
We construct \(X\) as the compactified relative Jacobian of a
genus-two pencil on a numerical Campedelli surface. Arithmetic
monodromy lets us compute the integral cohomology needed to
identify the two manifolds by Wall's theorem.

We derive obstructions to effective smooth actions of compact
connected nonabelian Lie groups from the cubic intersection form
and the first Pontryagin class. They rule out such actions on
K3-fibered Calabi--Yau threefolds with \(b_1=0\), even without
assuming that the action preserves the fibration.
\end{abstract}
\maketitle

\section{Introduction and main results}

On a closed Ricci-flat manifold every Killing field is parallel
by the Bochner formula. Such fields commute, so the identity
component of the isometry group is a torus. S.-T.~Yau asked
which Calabi--Yau manifolds admit nonabelian continuous symmetries
when the action need not preserve the metric.

We consider smooth actions of compact connected Lie groups.
An action is effective if only the identity fixes every point.
Han, Li, Liu and Shen \cite[Theorems~A and~E]{Han} constructed a
simply connected Calabi--Yau threefold with an effective circle
action. They also excluded effective smooth \(\SU(2)\) actions on
compact Kähler manifolds with vanishing real first Chern class in
complex dimensions at most five. As they observed \cite[\S1.3]{Han},
this leaves open the possibility of an effective \(\SO(3)\) action.

\begin{result}[Existence]\label{main}
There exists a simply connected smooth projective Calabi--Yau
threefold \(X\) of full holonomy \(\SU(3)\) whose underlying smooth
manifold admits an effective smooth \(\SO(3)\) action.
Moreover, \(h^{1,1}(X)=h^{2,1}(X)=2\).
\end{result}

Since \(b_1(X)=0\), every Ricci-flat metric on \(X\) has finite
isometry group. Indeed a nonzero parallel field would give a nonzero
harmonic one-form.

\begin{result}[Groups before and after a flop]\label{flop}
A single ordinary flop of \(X\) gives a simply connected smooth
projective Calabi--Yau threefold \(X^+\) of full holonomy \(\SU(3)\)
with the same Hodge numbers. The nontrivial compact connected Lie
groups admitting effective smooth actions are, up to isomorphism,
\(S^1\) and \(\SO(3)\) on \(X\), and \(S^1\) alone on \(X^+\).
\end{result}

Thus the existence of a nonabelian action can change under a flop,
even though both sides admit semifree circle actions with
diffeomorphic fixed sets.

\begin{result}[Obstructions from the cubic and the first Pontryagin class]\label{polar}
Let \(Y\) be a closed connected oriented smooth six-manifold with
\(b_1(Y)=0\), \(b_3(Y)>0\) and nonzero cubic intersection form.
Put \(V=H^2(Y,\Q)\). Suppose a compact connected nonabelian Lie
group acts smoothly and effectively on \(Y\).
\begin{enumerate}[label=\textup{(\roman*)},leftmargin=*]
\item For some nonzero \(a\in V\), the polar \(B_a\) of the cubic has rank one, where
\[
                 B_a(x,y)=\int_Y axy,\qquad x,y\in V .
\]
\item If the cup product \(\mu:\Sym^2 V\to H^4(Y,\Q)\) is
surjective, then every \(F\in V\) satisfies
\[
                 F^2=0\quad\Longrightarrow\quad \int_Y p_1(Y)F=0 .
\]
\end{enumerate}
\end{result}

For compact Kähler threefolds the cubic is nonzero by rational
approximation to a Kähler class. Hard Lefschetz gives surjectivity
of \(\mu\) over \(\R\), hence over \(\Q\).

\subsection*{Fibrations over curves}
Let \(Y\) be a compact connected Kähler threefold with \(b_1=0\)
and vanishing real first Chern class. Then \(b_3\ge2\) by Riemann--Roch
(see Corollary~\ref{fibers}). For a fibration over a curve with smooth
general fiber \(S\) of class \(F\),
\[
              F^2=0,\qquad \int_Y p_1(Y)F=-2e(S).
\]
By Theorem~\ref{polar}\textup{(ii)}, a nonabelian action as above
forces \(e(S)=0\), even if the action does not preserve the fibration.
A K3 fiber gives \(p_1(Y)F=-48\).
An abelian surface gives zero, and Theorem~\ref{main} realizes an
effective \(\SO(3)\) action in this case.

\subsection*{Wall invariants and the flop}
We match the integral cubic, Pontryagin pairing and remaining Wall
invariants of \(X\) with those of a smooth model \(M\).
Wall's theorem \cite{Wall} then gives a diffeomorphism carrying the
\(\SO(3)\) action to \(X\). Theorem~\ref{polar} in turn constrains
the cubic and the pairing. Write \(D=a\Theta+bF\) in the basis of the relative theta
divisor and a fiber, identifying divisors by strict transform.
\begin{center}
\small
\renewcommand{\arraystretch}{1.18}
\begin{tabular}{@{}l@{\qquad}c@{\qquad}c@{}}
\toprule
 & \(X\) & \(X^+\)\\
\midrule
Holonomy & \(\SU(3)\) & \(\SU(3)\)\\
\((h^{1,1},h^{2,1})\) & \((2,2)\) & \((2,2)\)\\
\midrule
\(D^3\) & \(2a^3+6a^2b\) & \(2a^3+6a^2b-b^3\)\\
\(p_1D\) & \(-16a\) & \(-16a-4b\)\\
\(\det B_D\) & \(-4a^2\) & \(-2(2a^2+ab+b^2)\)\\
Rank-one polar directions & \([F]\) & None\\
\midrule
Fixed set of a semifree \(S^1\)-action &
\(\Sigma_3\sqcup S^2\sqcup S^2\) & \(\Sigma_3\sqcup S^2\sqcup S^2\)\\
\addlinespace[2pt]
\textbf{Acting groups} & \(\boldsymbol{S^1,\ \SO(3)}\) & \(\boldsymbol{S^1}\)\\
\bottomrule
\end{tabular}
\end{center}
Here \(\Sigma_3\) is the closed orientable surface of genus three.
The groups are as in Theorem~\ref{flop}. On \(X\), \(F^2=0\) excludes a two-torus by
Proposition~\ref{spinrank}. The flop removes the only rank-one polar
direction, excluding nonabelian groups and two-tori by
Theorem~\ref{polar}\textup{(i)} and Proposition~\ref{torusrank}.
The circle action on \(X^+\) uses the surface links of Han, Li, Liu
and Shen \cite[Appendix~A]{Han}.

\subsection*{Why SO(3)?}
In a compact connected nonabelian Lie group a root determines
an \(\mathfrak{su}(2)\) subalgebra. Its inclusion integrates to
a homomorphism from \(\SU(2)\) with image \(\SU(2)\) or \(\SO(3)\).
Thus an effective nonabelian action restricts to an effective action
of one of these two groups. Pulling back the action
of Theorem~\ref{main} along \(\SU(2)\to\SO(3)\) gives a nontrivial
action with kernel \(\{\pm I\}\).

On simply connected compact Ricci-flat Kähler
\(n\)-folds of full holonomy \(\SU(n)\), Han, Li, Liu and Shen
\cite[Theorem~D]{Han} exclude even nontrivial smooth \(\SU(2)\)
actions when \(n\) is even or \(n\equiv1\pmod4\).
On the threefold constructed in their Theorem~A every compact connected
Lie group acting smoothly and effectively is a torus \cite[Thm.~4.12]{Han}.
Their Proposition~2.5 also shows that \(b_2(X)=2\) is optimal.
For simply connected compact Kähler threefolds with trivial
canonical bundle and torsion-free integral homology, \(b_2=1\)
rules out even a nontrivial smooth circle action.

\subsection*{Scalar curvature and the spin index}
Yau also drew attention to positive scalar curvature.
By Lawson and Yau \cite{LawsonYau}, an effective smooth action
of a compact connected nonabelian Lie group on a closed connected
manifold implies the existence of a metric of positive scalar
curvature. On a spin manifold this forces the real Dirac index
to vanish \cite{Hitchin}. In dimension six the index group
\(KO_6(\mathrm{pt})\) vanishes, and every closed simply connected
spin six-manifold admits such a metric by Stolz's theorem \cite{Stolz}.
Thus both \(X\) and \(X^+\) admit Ricci-flat metrics and metrics of
positive scalar curvature \cite[proof of Prop.~5.2]{DWW}.

\subsection*{Holomorphic versus smooth symmetries}
On the threefold of Theorem~\ref{main} we have
\[
   \Aut_{\mathrm{hol}}(X)\simeq\Z/2,\qquad
   \SO(3)\lhook\joinrel\longrightarrow\operatorname{Diff}(X).
\]
The only nonidentity holomorphic automorphism is fiberwise inversion.
The branch configurations give a two-dimensional Kuranishi chart on
which this automorphism group is constant (Theorem~\ref{family}).

\subsection*{The genus-two pencil}
The pencil on our simply connected numerical Campedelli surface has
eight nonseparating and six separating singular fibers
(Proposition~\ref{simple}). Its monodromy at every finite level is
maximal subject to fixing a Weierstrass point (Theorem~\ref{mono}).

\subsection*{Guide to the proofs}
Section~\ref{sec:strategy} explains how \(M\) suggests the choice of
\(X\). Section~\ref{sec:integral} recovers integral data from monodromy.
Section~\ref{sec:polar} proves Theorem~\ref{polar} independently of the
construction, and Section~\ref{sec:flop} applies it to the flop.

\subsection*{Acknowledgments}
I am grateful to Professor Shing-Tung Yau for posing the question that
motivated this work in a discussion with BIMSA postdoctoral researchers
in May 2026, and for drawing attention to its connection with positive
scalar curvature.

\section{Strategy and numerical constraints}\label{sec:strategy}

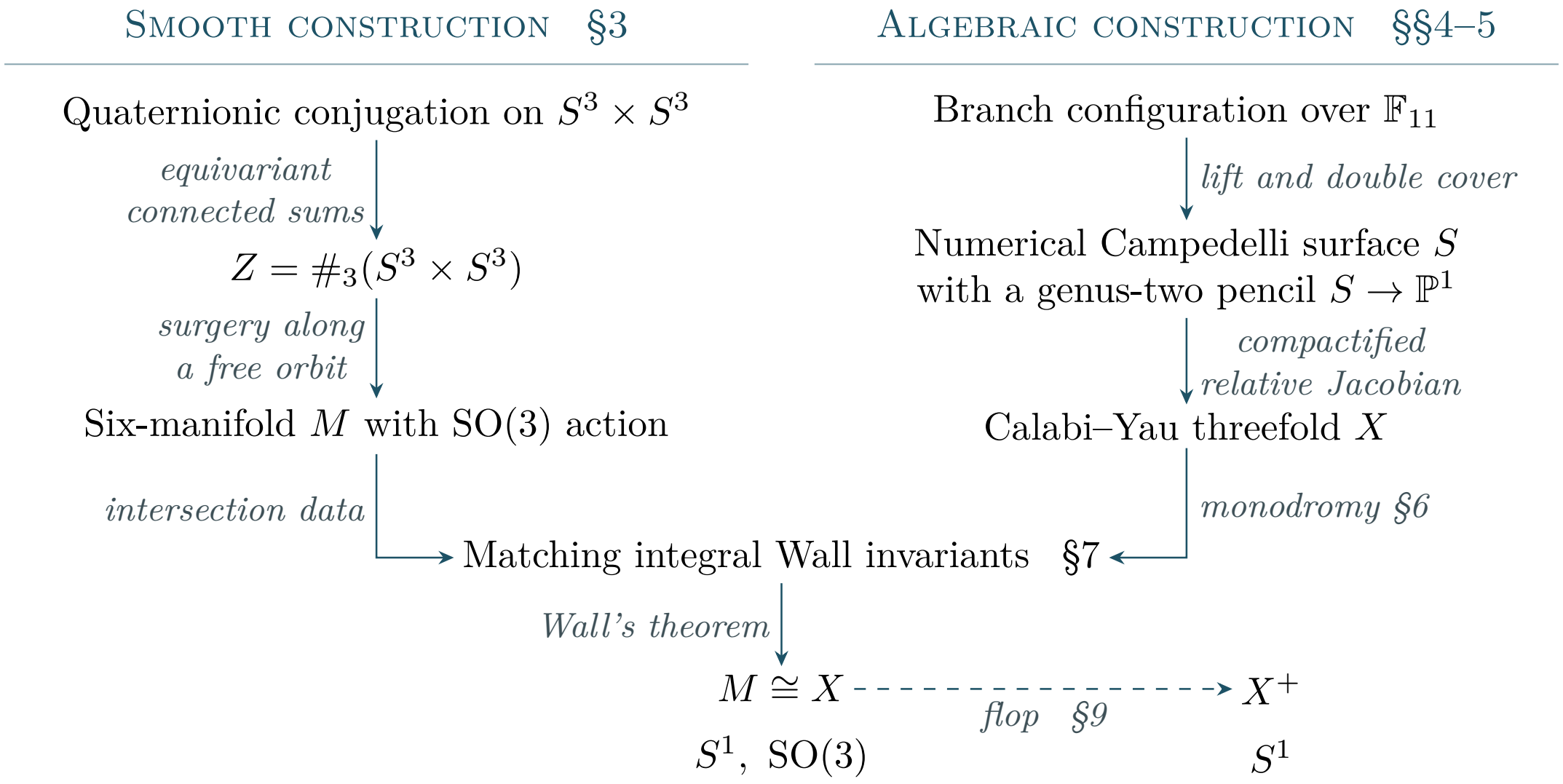
\begin{figure}[ht]
\centering
\begin{tikzpicture}[
  x=1cm,y=1.115cm, every node/.style={font=\small,align=center,inner sep=2pt},
  head/.style={font=\small\scshape,text=link},
  operation/.style={font=\footnotesize\itshape,text=muted!83!black,inner sep=3pt},
  patharrow/.style={draw=link,line width=.48pt,-{Stealth[length=4pt,width=3.5pt]}}]
  \node[head] at (-3.68,0) {Smooth construction \enspace\S\ref{sec:action}};
  \node[head] at ( 3.68,0) {Algebraic construction \enspace\S\S\ref{sec:surface}--\ref{sec:jac}};
  \draw[link!50,line width=.4pt] (-7.06,-.30)--(-.30,-.30)
                                  (.30,-.30)--(7.06,-.30);
  \node (l0) at (-3.68,-.69) {Quaternionic conjugation on \(S^3\times S^3\)};
  \node (r0) at ( 3.68,-.69) {Branch configuration over \(\F_{11}\)};
  \node (l1) at (-3.68,-1.97) {\(Z=\#_3(S^3\times S^3)\)};
  \node (r1) at ( 3.68,-1.97) {Numerical Campedelli surface \(S\)\\with a genus-two pencil \(S\to\PP^1\)};
  \node (l2) at (-3.68,-3.25) {Six-manifold \(M\) with \(\SO(3)\) action};
  \node (r2) at ( 3.68,-3.25) {Calabi--Yau threefold \(X\)};
  \draw[patharrow] (l0)--node[operation,left]{equivariant\\connected sums} (l1);
  \draw[patharrow] (r0)--node[operation,right]{lift and double cover} (r1);
  \draw[patharrow] (l1)--node[operation,left]{surgery along\\a free orbit} (l2);
  \draw[patharrow] (r1)--node[operation,right]{compactified\\relative Jacobian} (r2);
  \node (wall) at (0,-4.32) {Matching integral Wall invariants \enspace\S\ref{sec:wall}};
  \draw[patharrow] (l2.south) |- (wall.west);
  \node[operation,left] at (-3.68,-3.92) {intersection data};
  \draw[patharrow] (r2.south) |- (wall.east);
  \node[operation,right] at (3.68,-3.92) {monodromy \S\ref{sec:integral}};
  \node (x) at (0,-5.39) {\(M\cong X\)};
  \node (plus) at (4.45,-5.39) {\(X^+\)};
  \draw[patharrow] (wall)--node[operation,left]{Wall's theorem} (x);
  \draw[patharrow,dashed] (x.east)--node[operation,below]{flop \enspace\S\ref{sec:flop}} (plus.west);
  \node at (0,-5.94) {\(S^1,\ \SO(3)\)};
  \node at (4.45,-5.94) {\(S^1\)};
\end{tikzpicture}
\caption{The last row lists the nontrivial compact connected Lie groups
acting smoothly and effectively. No equivariance of the flop is assumed.}
\label{fig:wall}
\end{figure}

Following the strategy of Han, Li, Liu and Shen \cite[Appendix~A]{Han},
we construct the group action and the complex structure separately
and identify the resulting manifolds by Wall's theorem.
They choose linking numbers to match the invariants of a given
threefold. Here we start with a smooth \(\SO(3)\)-manifold. The main difficulty is to realize
its integral cohomology ring and first Pontryagin class on a
Calabi--Yau threefold (Figure~\ref{fig:wall}).

\subsection{The topological target}
Starting with simultaneous quaternionic conjugation on \(S^3\times S^3\), we
take equivariant connected sums to obtain \(b_3=6\). Replacing a
neighborhood of a free orbit by a disk bundle adds two degree-two
classes. The resulting simply connected spin six-manifold \(M\)
has torsion-free cohomology and an integral basis \(U,F\) of
\(H^2\) with
\begin{equation}\label{wall}
 U^3=-8,\qquad U^2F=2,\qquad F^2=0,\qquad
 p_1U=16,\qquad p_1F=0 .
\end{equation}
Products in top degree denote evaluation on the fundamental class.

\subsection{From the cubic to a theta surface}
The relation \(F^2=0\) suggests a fibration over a curve. For a
smooth fiber \(A\), \(p_1F=-2e(A)\). Thus \(p_1F=0\) points to an abelian surface and rules out a
K3 surface, even if the action does not preserve the fibration
(Corollary~\ref{fibers}).

A principal polarization on an abelian surface has square two, so we seek
\(D\) with \(D^2F=2\). Since \((aU+kF)^2F=2a^2\), the integral
candidates are \(\pm\Theta_k\) with \(\Theta_k=-U+kF\), \(k\in\Z\).
Using~\eqref{wall}, we obtain
\[
 \Theta_k^2F=2,\qquad \Theta_k^3=8+6k,\qquad p_1\Theta_k=-16 .
\]
For a smooth divisor \(D\) on a Calabi--Yau threefold, adjunction
gives \(K_D^2=D^3\). We look for the smallest positive cube.
It is \(2\) among the \(\Theta_k\) and \(4\) among their negatives,
so the unique minimizing class is \mbox{\(\Theta=\Theta_{-1}=-U-F\)}.

If \(\Theta_k\) is represented by a smooth divisor, then
\(c_2\Theta_k=-\tfrac12p_1\Theta_k=8\). Noether's formula gives
\(\chi(\OO_{\Theta_k})=(2\Theta_k^3+c_2\Theta_k)/12=2+k\).
For \(k=-1\) we obtain
\[
 K_\Theta^2=2,\qquad e(\Theta)=c_2\Theta+\Theta^3=10,\qquad
 \chi(\OO_\Theta)=1 .
\]
This suggests a numerical Campedelli surface, a minimal surface of
general type with \(p_g=q=0\) and \(K^2=2\). Moreover a smooth
connected curve cut out by \(\Theta\) on an abelian surface fiber
has self-intersection two and hence genus two. Conversely a genus-two
curve embeds as a principal theta divisor in its Jacobian. We
therefore seek a genus-two pencil on a numerical Campedelli surface
\(S\), and construct \(X\) as its compactified relative Jacobian.
The section of the pencil will let us embed \(S\) in \(X\).

\subsection{Why eight nonseparating and six separating fibers?}
For a genus-two Lefschetz fibration over the sphere with one node
per singular fiber, let \(n\) and \(s\) count the nonseparating
and separating nodes. Every genus-two fibration of this kind is
hyperelliptic. The Euler characteristic and the Matsumoto--Endo
signature formula \cite[Thms.~4.4 and~4.8]{Endo},
\cite[Lem.~4]{BK} yield the two equations
\[
 e(S)=n+s-4=10,\qquad
 \sigma(S)=-\frac{3n+s}{5}=\frac{K_S^2-2e(S)}{3}=-6.
\]
Thus \(n+s=14\) and \(3n+s=30\), forcing \((n,s)=(8,6)\).

A genus-two double cover of a line needs six branch points.
On \(\PP^1_x\times\PP^1_t\) choose the diagonal as a marked
branch section, leaving a curve \(Q=0\) of bidegree \((5,b)\).
At each of the six separating parameters we include the vertical
fiber in the branch locus and arrange the horizontal branches
in two triples. The triple containing the diagonal requires a
double point of \(Q\) there, and the other requires a triple
point off the diagonal. Requiring ordinary crossings and no other
intersections with the diagonal gives \(5+b=6\cdot2\), hence
\(b=7\). The binary quintic discriminant has degree \(8\cdot7=56\).
Each marked fiber accounts for eight zeros counted with multiplicity,
leaving eight simple collisions in the configuration we construct.

\begin{center}
\small
\begin{tabular}{@{}l@{\quad}ll@{}}
\toprule
 & Nonseparating & Separating\\
\midrule
Number of fibers & \(8\) & \(6\)\\
Curve fiber & Irreducible, one node & Two elliptic curves, one node\\
Jacobian fiber & Compactified generalized Jacobian & Product of elliptic curves\\
Jacobian fiber smooth & No & Yes\\
Monodromy on \(H_1\) & Transvection & Identity\\
Use in the proof & Vanishing cycles & Surface invariants\\
\bottomrule
\end{tabular}
\end{center}

\subsection{Why arithmetic enters}
We find the branch configuration over \(\F_{11}\). A nonsingular
minor of the incidence equations lifts it to characteristic zero.
The same reduction controls the topology. For a smooth fiber \(C\)
put \(V=H_1(C,\F_\ell)\) and let \(G_\ell\) denote the geometric
monodromy group. We need, for every prime \(\ell\),
\[
            V^{G_\ell}=0,\qquad
            \dim(\textstyle\bigwedge^2 V^*)^{G_\ell}=1.
\]
For \(\ell\ne11\), the space \(V^{G_\ell}\) embeds as a Galois
module into the \(\ell\)-torsion of each of the two Jacobians at
\(t=2,3\). Their Frobenius polynomials have resultant \(11^6\),
which excludes a common nonzero submodule. At \(11\) we use
\(H^1(S,\F_{11})=0\). Finally Frobenius permutes the eight simple
collisions in cycles of lengths seven and one. This prevents a
splitting into two invariant symplectic planes, forcing the
exterior-square assertion. Section~\ref{sec:integral} uses both
statements to rule out additional degree-two classes and integral
torsion.

\section{A smooth manifold with the required action}\label{sec:action}

We give the construction explicitly to make the sufficiency of the
data \eqref{wall} clear. All orientations in this section are smooth
orientations, and the cohomology coefficients are integral.

\begin{prop}\label{smooth}
There is a closed, oriented, simply connected spin six-manifold
\(M\) with torsion-free cohomology, \(b_3=6\), an integral basis
of \(H^2\) satisfying \eqref{wall}, and an effective smooth
\(G=\SO(3)\) action. There are eight \(G\)-fixed points. A maximal
circle acts semifreely with fixed set the disjoint union of a
genus-three surface and two spheres.
\end{prop}

\begin{proof}
\emph{Equivariant surgery.}
Let \(G\) act on \(D=S^2\times S^2\) by rotations of the first
factor. Let \(\alpha,\beta\) be the positive generators from the
two factors. Use the oriented tangent plane of the first sphere as
a complex line, and tensor its pullback with a complex line of
degree four from the second sphere. Its disk bundle \(A\) has
zero section \(D\) with normal Euler class \(2\alpha+4\beta\).
The \(G\)-action off \(D\) is free, since the stabilizing circle
acts with weight one on every fiber. Its boundary is a principal
\(G\)-bundle over the second sphere, induced from the circle bundle
of degree four. The class in \(\pi_1(G)=\Z/2\) is zero. Thus
\(\partial A\) is equivariantly \(G\times S^2\).

Next let \(G\) act on \(S^3\times S^3\) by simultaneous quaternionic
conjugation. A point is free when the two imaginary parts are
linearly independent. Otherwise the stabilizer is a circle or all
of \(G\). At each of the four full fixed points the tangent module
is \(\R^3\oplus\R^3\) with two standard actions. A reflection on
the multiplicity space gives an orientation-reversing equivariant
isomorphism. Take equivariant connected sums at full fixed points
to form
\[
                      Z=\mathop{\#}_{3}(S^3\times S^3).
\]
There are still full fixed points. In the first summand, away from
the connected sums, write the two quaternions as
\[
        a+\sqrt{1-a^2}\,u,\qquad b+\sqrt{1-b^2}\,v,
        \qquad u,v\in S^2,\qquad c=u\cdot v .
\]
Near \(a=b=c=0\) the coordinates \((a,b,c)\) and the oriented
frame from Gram--Schmidt on \(u,v\) give a product with \(G\).
For small \(\delta>0\) remove the open tube
\(a^2+b^2+c^2<\delta^2\) and call the complement \(B_0\).
Glue \(A\) to \(B_0\) by an orientation-reversing equivariant
product diffeomorphism of the boundaries \(G\times S^2\), reversing
the sphere factor if necessary. Orient \(M\) by the product
orientation on \(D\) and the complex orientation on the disk fibers
of \(A\). The free orbits make the action effective.

\emph{Fixed sets.}
There are \(3\cdot4-2\cdot2=8\) full fixed points, all in \(B_0\).
A maximal circle fixes the product of two circles in each
quaternionic summand. The equivariant connected sums take the
ordinary connected sum on these tori, giving genus three. The
disk bundle contributes two first-factor poles times the second
sphere. As distinct rotation circles in \(G\) meet trivially,
the circle is free away from these three fixed surfaces.

\emph{Simple connectivity and spin structures.}
Both pieces are simply connected. For \(B_0\) this follows by
general position since the removed orbit has codimension three.
Van Kampen gives \(\pi_1(M)=1\). Both pieces are spin. For \(A\)
use the even Euler class of the line bundle and the spin base.
For \(B_0\) use the spin connected sum \(Z\).
We check the spin structures on the boundary, including the
normal line and reversing it in the gluing. Let \(g_s\) rotate
through \(2\pi s\) about a fixed axis, representing the generator
of \(\pi_1(G)\). For an oriented frame \(e\) on either piece,
the monodromy of the spin double cover along \(Dg_s(e)\) is
constant as \(e\) moves in the connected oriented frame bundle.
Compute it at a pole on \(D\) and a full fixed point of \(B_0\),
respectively.
In each case two real planes rotate once, giving the zero class in
\(\pi_1(\SO(6))\), so the lift closes. Equivariance identifies the
two frame loops at the boundary. Their projections generate
\(\pi_1(G\times S^2)=\Z/2\), so the difference of the two spin
structures in \(H^1(G\times S^2,\Z/2)\) vanishes. Hence \(M\) is spin.

\emph{Integral cohomology.}
The inclusion of a boundary orbit in \(B_0\) is nullhomotopic.
Apply the action along a path to a full fixed point. The same
holds for the removed orbit in \(Z\). The Thom sequence of
\((Z,B_0)\), using \(H^2(Z)=0\), now gives
\[
 H^2(B_0)=\Z\gamma,\qquad H^3(B_0)\simeq H^3(Z)=\Z^6.
\]
Indeed the Thom generator in degree three maps to the dual of
the removed orbit, which is zero, and \(H^1(G)=0\).
The meridian degree of \(\gamma\) is one up to sign, by the
connecting map to the Thom group.

The circle-bundle sequence of \(\partial A\to D\) gives
\[
 H^2(\partial A)=
 (\Z\alpha\oplus\Z\beta)/\langle 2\alpha+4\beta\rangle
       =\Z\beta\oplus(\Z/2)(\alpha+2\beta).
\]
The torsion generator restricts nontrivially on a \(G\)-orbit,
by the circle bundle of degree two over the first \(S^2\).
The restriction of \(\gamma\) therefore has zero torsion coordinate
by the nullhomotopy, and equals \(\beta\) after a sign choice.
As \(H^1(\partial A)=0\), Mayer--Vietoris identifies \(H^2(M)\)
by restriction to \(A\) with
\[
                       2\Z\alpha\oplus\Z\beta .
\]
The restriction from \(H^2(A)\) onto \(H^2(\partial A)\) is
surjective, so \(H^3(M)\) injects into the free group \(H^3(B_0)\).
Universal coefficients and duality give torsion-freeness in all
degrees. Since \(e(M)=e(D)+e(Z)=4-4=0\), we get \(b_3(M)=6\).

\emph{The cubic form and the first Pontryagin class.}
Write \(F\) for the element restricting to \(\beta\) and
\(d=\PD[D]\) for the element restricting to \(2\alpha+4\beta\).
Set \(U=d-4F\). To represent the dual of \(F\), take in \(B_0\)
the four-manifold with boundary
\[
           a=b=0,\qquad u\cdot v\ge\delta .
\]
It is a tangent disk bundle of \(S^2\), by projecting \(v\) to
the tangent plane at \(u\). Its boundary is a single free orbit.
Cap it in \(A\) with the disk bundle over the corresponding
first-factor sphere. This too is a tangent disk bundle of \(S^2\).
Using radial collars the union \(N\) is smooth. In the two standard
disk bundle models the boundary identification is equivariant,
hence a right translation of \(G\) and isotopic to the identity.
Consequently \(N\) is diffeomorphic to the double of the tangent
disk bundle, namely \(S(TS^2\oplus\R)\cong S^2\times S^2\).

The normal bundle of \(N\) is trivial on each half, framed by
the real-part coordinates on one half and by the second sphere
coordinates on the other. The two framings along the common orbit
are invariant, so their change of basis is constant and they glue
after a constant adjustment. The intersection of \(N\) with \(D\)
is a transverse first-factor sphere. By the injective restriction
to \(D\) we have \(\PD[N]=F\) after orienting \(N\). Triviality
of the normal bundle and \(p_1(TN)=0\) give
\[
                   F^2=0,\qquad p_1(M)F=0 .
\]
Finally, restriction to \(D\) gives
\[
 d^3=16,\qquad d^2F=2,\qquad
 p_1(M)d=3\operatorname{sign}(D)+\int_D(2\alpha+4\beta)^2=16 .
\]
Substitution of \(U=d-4F\) proves \eqref{wall}.
\end{proof}

\section{A Campedelli surface with a genus-two pencil}\label{sec:surface}

\subsection{The branch configuration}\label{sec:lift}

Work on \(P=\PP^1_x\times\PP^1_t\) with projection to \(t\).
A bidegree \((a,b)\) gives degree \(a\) on a fiber of this projection.
Write \(W_0\) for the diagonal \(x=t\). We seek a curve \(Q=0\) of
bidegree \((5,7)\). At each of six distinct parameters \(t_i\)
we impose a double point at \(a_i=(t_i,t_i)\) and a triple point at
\(b_i=(r_i,t_i)\), with \(r_i\ne t_i\).
We want the tangent lines at each point distinct and nonvertical,
and those at \(a_i\) distinct from the diagonal.

\begin{lem}\label{lift}
Such a configuration exists over a number field \(K\subset\Q_{11}\)
with reduction \eqref{coeff} and \eqref{orbits} at the indicated
place. The marked parameters remain distinct after reduction.
Writing \(h\) for the binary sextic cutting them out, we have
\(\disc_x Q=h^8 D\) for a separable binary octic \(D\) coprime
to \(h\). Some element of \(\Gal(\overline K/K)\) acts on the
roots of \(D\) with cycle type \((7,1)\).
\end{lem}

Appendix~\ref{app:cert} gives the coefficients modulo 11 and the
proof by Hensel lifting. The two clusters of branches at each
marked fiber have distinct slopes. Thus the order of vanishing
of the discriminant there is
\(2\binom22+2\binom32=8\). The residual octic factors modulo 11
as a linear form times an irreducible septic, giving the required
permutation. We use the specific lift of Appendix~\ref{app:cert}
throughout, and fix an embedding of \(K\) into \(\C\) for topological
arguments. The last parameter stays at infinity. We normalize \(h\)
as the product of the three homogenized factors of the lift.

\subsection{The double cover}

\begin{prop}\label{surface}
There is a smooth projective surface \(S\) with a morphism
\(f:S\to B=\PP^1_t\) and a section through the smooth locus.
Its smooth fibers are the genus-two curves
\begin{equation}\label{curves}
                     y^2=h(t)(x-t)Q(x,t).
\end{equation}
The eight parameters of the residual octic give irreducible fibers
with one ordinary node. The six marked fibers each consist of two
smooth elliptic curves meeting transversally at one point. All fibers
are reduced. Moreover \(p_g(S)=q(S)=0\),
\(K_S^2=2\), and \(S\) is minimal of general type.
\end{prop}

\begin{proof}
On \(P\) take the branch divisor consisting of \(W_0\), the quintic,
and the six marked vertical fibers. It has bidegree \((6,14)\).
The curve \(W_0\) meets the quintic only at the six prescribed
double points, since the intersection degree is \(12\) and each
point contributes two. Away from the marked fibers a simple zero
of the binary discriminant gives precisely one double root,
with all other roots simple and the discriminant crossed
transversally. Indeed after separating the simple roots the
remaining quadratic is locally a unit times a translated square
minus a function with a simple zero. In particular the quintic
is smooth there. A vertical component would force higher
discriminant multiplicity, and is also excluded at the marked
fibers by the tangent test.

The total branch divisor has twelve ordinary quadruple points,
at \(a_i,b_i\). Blow up these points to obtain \(R\) with exceptional
curves \(E_j\) for \(1\le j\le12\). Use \(H,T\) for the pullbacks of
the classes of a constant-\(x\) line and a fiber, respectively.
The strict transform of the branch divisor is smooth with disjoint
components and class \(2L\), where
\[
   L=3H+7T-2\sum_j E_j,\qquad
   K_R+L=H+5T-\sum_j E_j.
\]
Take the smooth double cover \(p:\widehat S\to R\) branched there,
using the equation \eqref{curves} on the affine open. The preimage
of each \(E_j\) is a smooth elliptic curve, branched at four points
over \(E_j\). Each strict transform of a marked vertical fiber is
a \((-2)\)-curve in the branch locus. Its reduced inverse image
is a rational \((-1)\)-curve \(D_i\). The fiber on \(\widehat S\)
is \(A_i+2D_i+B_i\), where \(A_i,B_i\) lie over the two exceptional
curves and each meets \(D_i\) transversally once at distinct points.
Contracting the six \(D_i\) gives the asserted smooth \(S\) and
its six separating fibers. The diagonal ramification curve gives
the section, disjoint from their nodes. The other eight singular
fibers are double covers with one colliding pair of branch points
and four remaining simple branch points, hence irreducible with
one node. The total surface is smooth at each node, so each
smoothing parameter has order one.

By the double cover formulas,
\[
 K_{\widehat S}^2=2(10-12)=-4,\qquad
 \chi(\OO_{\widehat S})=2+\tfrac12 L(K_R+L)
                    =2+\tfrac12(15+7-24)=1 .
\]
There is no nonzero section of \(\OO_R(K_R+L)\). A form of bidegree
\((1,5)\) through the twelve points vanishes at two distinct
points on each of six fibers and must contain them all.
Since \(R\) is rational, this gives \(p_g(\widehat S)=0\).
Contraction proves the asserted invariants of \(S\).
In particular \(e(S)=12\chi(\OO_S)-K_S^2=10\).

Let \(C\) denote a general fiber. We have \(K_SC=2\) and \(C\)
is nef. Riemann--Roch gives quadratic growth of \(h^0(mK_S)\)
since \((1-m)K_S\) has negative intersection with \(C\) for \(m>1\).
If a \((-1)\)-curve were present it would be horizontal, of
degree \(d\ge1\). After its contraction to a smooth surface \(S_1\),
the moving curve \(C_1\) has \(C_1^2=d^2\) and \(K_{S_1}C_1=2-d\).
The latter is positive because \(K_{S_1}\) is big and \(C_1\)
is nef and nonzero. Thus \(d=1\), contradicting
\((K_{S_1}C_1)^2\ge K_{S_1}^2 C_1^2=3\).
\end{proof}

One classical consequence will supply the prime \(11\) in the
monodromy argument. The algebraic
fundamental group of a numerical Campedelli surface has order at
most nine \cite[Ch.~VII, \S10]{BHPV}, as recalled in
\cite[\S1]{Mendes}. In particular
\begin{equation}\label{eleven}
                      H^1(S,\F_{11})=0 .
\end{equation}
Indeed a nonzero class would give a connected cyclic étale cover of
degree eleven by the Riemann existence theorem. For a direct proof
of \eqref{eleven} using reduction at 11, see
Appendix~\ref{sec:eleven}. We will determine the full fundamental
group of \(S\) only after the proof of Theorem~\ref{main}.

\section{The compactified relative Jacobian}\label{sec:jac}

We now work over \(\C\). Denote the section of \(f\) by \(W\)
and write \(B^\circ\subset B\) for the complement of the fourteen
singular parameters of the pencil.

\begin{prop}\label{jac}
The degree-zero relative Jacobian admits a smooth projective
compactification \(\pi:X\to B\) with a zero section. At a separating
fiber the Jacobian is the product of the two elliptic curves.
At a nonseparating fiber it is the irreducible compactified
Jacobian of the nodal curve. There are no other singular fibers.
Moreover \(K_X\simeq\OO_X\), and \(S\) embeds over \(B\) as a
smooth divisor \(\Theta\) inducing a principal polarization on
every smooth Jacobian of a smooth curve in the family.
\end{prop}

\begin{proof}
\emph{Projectivity and the fibers.}
The morphism \(f\) is projective and flat over the smooth curve
\(B\), and its fibers are stable curves. Take \(d\) sufficiently
large that \(\omega_{S/B}^{d}\) is relatively very ample.
Use the relative Simpson space of pure sheaves on the fibers
with Hilbert polynomial \(2dn-1\). It is projective over \(B\),
and universal families exist étale locally on the stable locus
\cite[Thm.~1.21(2),(4)]{Simpson}.
The given polynomial makes semistability equivalent to stability,
since its leading coefficient and constant term are coprime.
Take \(X\) to be the reduced closure of the relative degree-zero
Jacobian over \(B^\circ\) in the relative moduli space.

In any limit the rank on every component is one. Indeed one may
take a trait through the point with generic point over the smooth
locus and use a representing family after a base change. At a smooth
point of any component of the special curve the pure sheaf is free
of some rank. Lift a basis there. Nakayama gives a surjection from
a free module, and flatness over the trait makes the reduction of
its kernel zero. Hence it is an isomorphism near that point. This
neighborhood meets the generic fiber by flatness of the curve
family, so the rank is one.
On an integral fiber all rank-one torsion-free sheaves of degree
zero are stable. On \(C=A\cup B'\) with two elliptic components
meeting in a single node, a sheaf nonfree at the node is a direct
sum from the two components and cannot be stable. For a line bundle
of multidegree \((a,-a)\), the maximal subsheaves supported on
one component have Euler characteristics \(a-1,-a-1\).
Stability requires both to be strictly less than \(-1/2\), giving
exactly \(a=0\). Hence the special Jacobian at a separating
parameter is \(\Pic^0(A)\times\Pic^0(B')\).
All these line bundles occur since the relative Picard functor of
a family of curves is smooth at line bundles, with obstruction
group \(H^2(C,\OO_C)=0\). The locus of line bundles is the smooth
group scheme \(\JJ=\Pic^0_{S/B}\) of multidegree zero and contains
the zero section.

For an irreducible nodal curve \(C_0\), write
\(\nu:E\to C_0\) for its elliptic normalization, with \(a,b\in E\)
over the node. Such a compactified Jacobian is obtained from a
\(\PP^1\)-bundle over \(\Pic^0(E)\) by identifying the zero and
infinity sections by a translation \cite[\S2.1]{Sawon}.
Explicitly take a degree-zero bundle \(L\) on \(E\) and the kernel
of a one-dimensional quotient of \(\nu_*L\) at the node specified
by a quotient of \(L_a\oplus L_b\). Noncoordinate quotients give
line bundles. The two coordinate quotients give
\(\nu_*L(-a)\) and \(\nu_*L(-b)\). They account for all nonfree
sheaves and exhibit them as limits of line bundles. This also
shows that \(X\setminus\JJ\) consists of eight elliptic curves.

\emph{Smoothness of the total space.}
At a nonfree sheaf \(I=\nu_*M\), the tangent dimension in the
fixed-curve moduli is three. Indeed the tangent space is
\(\Ext^1_{C_0}(I,I)\). The endomorphism sheaf is
\(\nu_*\OO_E\), contributing one dimension to this group via
\(H^1\). At the node put \(R_0=\C[[x,y]]/(xy)\).
The completed module is
\(R_0/(y)\oplus R_0/(x)\). The two alternating multiplication
resolutions by \(x,y\) give zero self-\(\Ext^1\) for either summand
and one-dimensional \(\Ext^1\) for each of the two cross terms.
This accounts for the other two dimensions.

No first-order deformation of \(I\) can have a nonzero base
tangent. In fact a nonzero tangent would give a flat deformation
over the dual numbers with \(xy=\epsilon\) after rescaling.
Lift the generator \(e\) of the first summand. Then \(ye=\epsilon m\)
and \(\epsilon e=xye=\epsilon xm\). Flatness implies
\(\bar e=x\bar m\) after reduction, impossible in \(R_0/(y)\).
The local universal families justify this deformation test, since
line bundles over the dual numbers are trivial. Equivalently, in
the miniversal deformation of the node with its nonfree module the
node parameter is \(uv\) \cite[Def.~3.11 and Lem.~3.14]{CMKV}.
Thus the full tangent space lies in the fixed-curve tangent space
of dimension three. At every closed point the irreducible
reduced closure \(X\) has local dimension three, proving smoothness.
Since \(X\) is integral and dominates the smooth curve \(B\), the map
is flat. Its fibers are Cartier in smooth \(X\), hence Cohen--Macaulay.
They are generically smooth, hence reduced.

\emph{Canonical bundle.}
By cohomology and base change \(R^1 f_*\OO_S\) is a rank-two
vector bundle. Its two cohomology groups on \(B\) vanish by
Leray, connectedness of the fibers and \(p_g(S)=q(S)=0\).
Consequently
\[
          \Lie(\JJ/B)=R^1 f_*\OO_S=\OO_B(-1)^{\oplus2}.
\]
Translation identifies the relative cotangent bundle on \(\JJ\)
with the pullback of the dual Lie bundle. Hence
\(K_{\JJ}=\pi^*(K_B\otimes\OO_B(2))\simeq\OO_{\JJ}\).
The omitted set has codimension two in smooth \(X\), giving
\(K_X\simeq\OO_X\).

\emph{The relative Abel map.}
Over the integral fibers use \(P\mapsto\mathfrak m_P\otimes\OO(W)\),
where \(\mathfrak m_P\) is the ideal of the point on its fiber.
The relative diagonal ideal is flat over the parameter point.
For clarity we check the fiberwise embedding here, cf.\
\cite[\S3]{CCE}. Write \(I=\mathfrak m_P\) on an integral fiber
\(C_0\). Then \(\Hom(I,\OO_{C_0})=\C\). For smooth \(P\) this
follows from the absence of a degree-one pencil. At the node the
dual ideal is \(\nu_*\OO_E\), by the two-branch description above.
Thus the quotient point is determined by the ideal up to isomorphism.
The differential of the map forgetting the inclusion of the ideal
is the connecting map
\[
      \Hom(I,k(P))\longrightarrow \Ext^1_{C_0}(I,I)
\]
for \(0\to I\to\OO_{C_0}\to k(P)\to0\), as seen by pulling back
this sequence along a first-order variation of the quotient.
It is injective since all maps \(I\to\OO_{C_0}\) are multiples
of the inclusion. Properness, pointwise injectivity and injectivity
on tangent spaces give a closed immersion.

At a separating fiber \(A\cup B'\) with the
section on \(A\), the same formula works near smooth points of
\(A\). For smooth points on \(B'\) twist on the curve factor by
\(\OO_S(-B')\). At the node \(o\) the restrictions of this twister
to \(A,B'\) are \(\OO_A(-o),\OO_{B'}(o)\), respectively, since
\(A+B'\) is a fiber. This restores multidegree \((0,0)\) and gives
\[
  P\in A\longmapsto (\OO_A(W-P),\OO_{B'}),\qquad
  P\in B'\longmapsto (\OO_A(W-o),\OO_{B'}(o-P)).
\]
They agree off that fiber with the original rational map.
At the node itself the rational map extends. Resolve the
indeterminacy on the smooth surface by point blowups. Every
exceptional rational curve over the node maps into an abelian
surface, hence is contracted. Connectedness of the exceptional
fiber and normality of \(S\) give descent, for instance by
taking the graph. The two elliptic curves map isomorphically to
transverse translates of the factors, giving a closed immersion
on the whole nodal fiber.

The resulting proper morphism \(S\to X\) is quasi-finite, hence
finite. The map on structure sheaves is surjective by the fiberwise
closed immersions and Nakayama's lemma. This gives \(\Theta\).
On a smooth genus-two Jacobian the Abel image, up to translation
and inversion, is its principal theta divisor.
\end{proof}

\section{Arithmetic monodromy and integral topology}\label{sec:integral}

\subsection{Monodromy modulo every prime}\label{sec:mon}

Choose arcs from a base point in \(B^\circ\) to the fourteen
singular parameters meeting only at their common base point.
The resulting based meridians generate \(\pi_1(B^\circ)\).
For a prime \(\ell\), write \(V=H_1(C,\F_\ell)\) with its symplectic
intersection pairing \(\langle\ ,\ \rangle\), and let \(G_\ell\)
be the image of the geometric monodromy of \(f\) over \(B^\circ\).
On the Jacobian this is the monodromy on \(\ell\)-torsion, by the
description of a complex Jacobian as a torus with homology lattice
\(H_1(C,\Z)\). The six separating twists act trivially on \(V\).
The remaining eight act by transvections along nonzero vectors
\(v_1,\dots,v_8\), by Picard--Lefschetz. A nonseparating simple
closed curve is primitive, including after reduction at \(\ell=2\).

\begin{lem}\label{span}
For every prime \(\ell\), \(V^{G_\ell}=0\).
Equivalently, the eight \(v_i\) span \(V\).
\end{lem}

\begin{proof}
For \(\ell=11\) use \eqref{eleven}. For a Lefschetz fibration over
a sphere with section, first homology of the total space is the
first homology of a smooth fiber modulo the vanishing cycles.
Indeed over a disk containing the critical values one attaches the
Lefschetz thimbles along those cycles. The complementary trivial
fibration adds no fiber relation, since the section closes the
boundary loop. Equivalently one can apply van Kampen with the
section as base point. The invariants of the transvections are
the symplectic orthogonal of the span of the cycles. This proves
the assertion for \(11\).

For \(\ell\ne11\), consider the finite étale group scheme of
\(\ell\)-torsion of the Jacobian over \(B^\circ\) defined over \(K\).
A monodromy-fixed point gives a section over \(\overline K\).
Indeed a singleton orbit corresponds to a degree-one component of
the finite étale cover. Geometric connected components over
\(\overline K\) remain connected over \(\C\).
Thus the invariants form a \(\Gal(\overline K/K)\)-module which
embeds by evaluation into the \(\ell\)-torsion of \emph{each}
\(K\)-rational smooth fiber's Jacobian. Evaluation is injective
because the base is geometrically connected and the cover is étale.

The fibers at \(t=2,3\) have good reduction at the specified place.
For their reductions the counts and the characteristic polynomials
of arithmetic Frobenius on the Jacobian Tate module are
\begin{equation}\label{counts}
\begin{array}{c|rr|l}
t & \#C_t(\F_{11}) & \#C_t(\F_{121}) & P_t(z)\\ \hline
2 &14&118& z^4+2z^3+22z+121\\
3 &11&143& z^4-z^3+11z^2-11z+121 .
\end{array}
\end{equation}
Here are details of the two counts. Put \(A_t(x)=h(t)(x-t)Q(x,t)\).
In ascending powers of \(x\) its coefficients modulo \(11\) are
\[
 A_2:\ (7,4,3,3,7,5,2),\qquad A_3:\ (8,3,0,2,5,10,3).
\]
For \(q=11,121\) let \(\chi_q\) denote the quadratic character,
extended by zero. Including the points at infinity gives
\[
 \#C_t(\F_q)=q+1+\chi_q([x^6]A_t)+\sum_{x\in\F_q}\chi_q(A_t(x)).
\]
The affine sums for \(q=11\) are \(3,-2\), respectively.
Write \(\F_{121}=\F_{11}(i)\), \(i^2=-1\), and put
\(S_t(y)=\sum_{x\in\F_{11}}\chi_{11}(A_t(x+iy)A_t(x-iy))\).
Since \(\chi_{121}=\chi_{11}\circ\operatorname{Norm}\) and
\(S_t(-y)=S_t(y)\), the affine sum for \(q=121\) is
\(S_t(0)+2\sum_{y=1}^5 S_t(y)\), where
\[
\begin{array}{c|rrrrrr}
y&0&1&2&3&4&5\\\hline
S_2(y)&9&5&-5&1&-5&-3\\
S_3(y)&10&5&1&1&-1&-1
\end{array}
\]
If the counts are \(N_1,N_2\),
put \(a=12-N_1\) and \(b=(a^2-122+N_2)/2\). The standard
Jacobian Frobenius formula \cite{Milne} gives
\(P_t=z^4-az^3+bz^2-11az+121\). Good reduction identifies
the \(\ell\)-torsion representations with those of the reductions
at this place.

The two polynomials have no common root modulo any \(\ell\ne11\).
A common root \(z\) would be nonzero. Setting \(w=z+11/z\) gives
\[
                w^2+2w-22=w^2-w-11=0.
\]
It follows that \(3w=11\), and substitution after multiplying the
second equation by nine gives \(-11=0\). Thus the two modules cannot
contain the same nonzero Frobenius submodule. This proves the lemma.
\end{proof}

\begin{lem}\label{exterior}
For every prime \(\ell\), the space
\((\bigwedge^2 V^*)^{G_\ell}\) has dimension one.
\end{lem}

\begin{proof}
Draw a graph on the eight generators by joining \(i\) to \(j\) when
\(\langle v_i,v_j\rangle\ne0\). The spans of the connected
components are mutually orthogonal. Since they span a nondegenerate
space by Lemma~\ref{span}, they are themselves nondegenerate and
their sum is direct. If the graph is disconnected there are exactly
two symplectic planes \(V_1,V_2\). Each requires at least two of the
eight generators.

These would be the only monodromy-invariant planes. In fact, if
an invariant subspace contains a vector with nonzero projection
onto \(V_j\), a transvection in \(V_j\) moves that vector, since
the transvection vectors there span \(V_j\). Subtracting gives a
nonzero multiple of one of the generating vectors. Continuing
along edges gives all of \(V_j\). This proves the assertion.

Equivalently the finite étale group of \(\ell\)-torsion over the
geometric open curve would have exactly two subgroup covers of
rank \(\ell^2\). They are algebraic over \(\overline K\), by the
same correspondence between monodromy orbits and components
used above. Each subgroup is a union of geometric connected components,
and its compatibility with addition can be checked after base
change to \(\C\). Hence the two subgroup covers are permuted
by \(\Gal(\overline K/K)\). The branch sets of their normal
completions on the base are precisely the two sets of parameters
belonging to the two graph components. Indeed the local permutation
on the elements of \(V_j\) is nonidentity exactly at the
transvections in that plane. This remains true for a disconnected
finite cover, taking the union of the branch sets of its components.

The element in Lemma~\ref{lift} has a seven-cycle on the eight
parameters. It cannot preserve a partition into two subsets of
size at least two, even up to interchange. Its square fixes both
subsets and still contains a seven-cycle. This contradiction proves
connectivity. The argument takes place over characteristic zero,
\emph{also when \(\ell=11\)}. No reduction of \(11\)-torsion
has been used.

An invariant alternating form can be written uniquely as
\(\langle A\,\cdot,\cdot\rangle\). Invariance makes \(A\) commute
with each transvection, hence preserve its image line
\(\im(T_i-1)=\F_\ell v_i\). If \(Av_i=\lambda_i v_i\),
commutation applied to \(v_j\) gives
\(\lambda_i=\lambda_j\) along every edge. Connectivity and spanning
make \(A\) scalar. The symplectic form provides a nonzero invariant.
This proof applies in characteristic two as well.
\end{proof}

\subsection{Integral topology and characteristic classes}\label{sec:top}

\begin{prop}\label{top}
The threefold \(X\) is simply connected, has torsion-free integral
cohomology and satisfies \eqref{wall} with \(U=-\Theta-F\), where
\(F\) is the class of a fiber. It has full holonomy \(\SU(3)\) and
\(h^{1,1}(X)=h^{2,1}(X)=2\).
\end{prop}

\begin{proof}
\emph{Fundamental group.}
Write \(B^*=B\setminus\{\text{eight nonseparating parameters}\}\)
and \(j:B^*\hookrightarrow B\). The smooth Jacobian fibration on
\(B^*\) has a section. Inclusion of its total space into \(X\)
is surjective on fundamental groups by general position. The
section kills all base loops in \(\pi_1(X)\) because it extends
over \(B\). Thus \(\pi_1(X)\) is a quotient of the abelian group
\(H_1(C,\Z)\) by relations including all monodromy differences.
For every \(\ell\), the transvection differences span \(V\)
by Lemma~\ref{span}. The quotient is a finitely generated
abelian group zero modulo every prime, so it is zero.

\emph{Specialization at the singular fibers.}
Fix a prime \(\ell\), and use coefficients \(k_\ell=\F_\ell\).
Let \(\VV=R^1\pi_*k_\ell|_{B^*}\). Its fiber is \(V^*\).
We first justify, integrally prime by prime, the comparisons
\begin{equation}\label{comparison}
 R^1\pi_*k_\ell=j_*\VV,\qquad
 R^2\pi_*k_\ell\lhook\joinrel\longrightarrow
                         j_*\bigwedge\nolimits^2\VV .
\end{equation}
For a singular fiber \(Z\), the \(\PP^1\)-bundle in the proof
of Proposition~\ref{jac} is topologically trivial, compatibly
with the two sections. Its two line summands are restrictions
of a Poincaré bundle and their ratio is topologically trivial
on the elliptic base. The gluing translation is isotopic to the
identity. Interpolating between the identity at one pole and the
inverse translation at the other gives a homeomorphism
\[
                  Z\simeq E\times(S^2/(0\sim\infty)).
\]
Here \(E\) may be identified topologically with \(\Pic^0(E)\).
In particular \(b_1(Z;k_\ell)=3,\ b_2(Z;k_\ell)=4\) and \(e(Z)=0\).

The degree-one specialization to a nearby fiber is injective.
For each sufficiently small disk \(\Delta\) about the singular
parameter, inclusion of a smooth fiber induces a surjection onto
\(\pi_1(\pi^{-1}\Delta)\). Indeed one can move loops off the
singular fiber, and the section contracts the base meridian in
the total space. Thus restriction on \(H^1\) is injective. Its
image lies in the monodromy invariants on the punctured disk.
Taking the direct limit over the disks and using proper base
change gives the claimed injection from \(H^1(Z,k_\ell)\). A single
transvection fixes a space of dimension three on \(V^*\), so the
first comparison in \eqref{comparison} follows.

In degree two the products of the three specializing classes
give three independent classes in the exterior algebra of a
smooth torus. The class of \(\Theta\) gives a fourth, since a
principal polarization is nondegenerate modulo every prime and
an element of the second exterior power of a three-dimensional
subspace has rank at most two. Indeed the integral polarization
has matrix determinant one, which also detects rank four at
\(\ell=2\) where its cup square vanishes. The source has dimension four.
This proves the second comparison, without assuming a local
invariant cycle theorem over finite fields.

\emph{The Leray spectral sequence.}
By Lemmas~\ref{span} and \ref{exterior} we have
\[
 H^0(B,j_*\VV)=0,\qquad
 \dim H^0(B,R^2\pi_*k_\ell)\le1 .
\]
Also \(H^2(B,j_*\VV)=H_c^2(B^*,\VV)=0\) by duality, since the
dual local system has no invariants and the quotient of \(j_*\VV\)
by \(j_!\VV\) is supported on points. The Euler characteristic is
\[
   \chi(B,j_*\VV)=4(2-8)+8\cdot3=0.
\]
Thus \(H^1(B,j_*\VV)=0\). The three terms in total degree two
of the Leray spectral sequence now give
\(\dim H^2(X,k_\ell)\le 1+0+1=2\).
The principal polarization on a smooth fiber is primitive,
and \(F\) has degree one on the section. Thus \(F,\Theta\) are
independent over \(\Q\) and every \(k_\ell\). Universal coefficients
give \(2=b_2(X)+\dim_{k_\ell} H^3(X,\Z)[\ell]\), so \(b_2(X)=2\)
and \(H^3(X,\Z)\) is torsion-free. Simple connectivity, duality and universal coefficients
now give torsion-freeness in every degree. All fibers have Euler
characteristic zero, so \(e(X)=0\) and \(b_3=6\).

\emph{Holonomy and Hodge numbers.}
The canonical bundle is trivial and \(X\) is simply connected, so
a Ricci-flat Kähler metric has full holonomy \(\SU(3)\) by the
Calabi--Yau theorem and the Ricci-flat Kähler decomposition theorem.
Indeed a nontrivial splitting in complex dimension three would
require a flat factor, impossible on a compact simply connected
manifold. The Hodge numbers follow.

\emph{The integral basis and characteristic classes.}
The fiber \(F\) is primitive by the section and \(F^2=0\).
Since \(\Theta^2 F=2\), writing \(\Theta=aH+bF\) in any integral
basis \(H,F\) gives \(a^2\mid2\), so \(\Theta,F\) form a basis.
The tangent sequence along the abelian fiber gives \(c_2(X)F=0\).
Along \(\Theta\simeq S\), adjunction gives
\[
     \Theta^3=K_S^2=2,\qquad
     c_2(X)\Theta=e(S)-K_S^2=8 .
\]
Taking \(U=-\Theta-F\) and using \(p_1(X)=-2c_2(X)\) yields
\eqref{wall}.
\end{proof}

\section{Identification by Wall's theorem}\label{sec:wall}

We can now compare the two manifolds over \(\Z\). On the smooth
model \(M\) use \(U=d-4F\), where \(d\) is dual to the zero section
of the disk bundle in Section~\ref{sec:action}. On \(X\) use
\(U=-\Theta-F\). In both bases the cubic and the Pontryagin
functional are
\[
   (aU+bF)^3=-8a^3+6a^2b,\qquad p_1(aU+bF)=16a .
\]
The integral basis assertions in Propositions~\ref{smooth}
and~\ref{top} are essential here. On \(M\) they depend on the
two-torsion in the boundary of the disk bundle, and on \(X\)
they use the primitive fiber and its theta polarization.

\begin{proof}[Proof of Theorem~\ref{main}]
The threefold in Proposition~\ref{top} is spin since \(c_1(X)=0\).
Both oriented manifolds \(X,M\) are simply connected and have
torsion-free integral homology. Their free degree-two lattices,
triple cup forms and first Pontryagin functionals agree under
the given bases. Their degree-three pairings are unimodular
alternating forms of the same rank six, hence isomorphic.
Wall's classification \cite[Thm.~5]{Wall} gives an orientation-preserving
diffeomorphism \(X\cong M\). Transporting the action of
Proposition~\ref{smooth} across this diffeomorphism proves the theorem.
\end{proof}

The diffeomorphism imposes no equivariance condition on the
Jacobian fibration. We will see in Corollary~\ref{rigid} that the
fixed sets in Proposition~\ref{smooth} are forced by the topology
of \(X\), independently of the construction.

\section{Cohomological obstructions and fixed-point rigidity}\label{sec:polar}

For nonabelian groups we first lift quadratic relations to obtain
a rank-one polar, then use the normal weights of the fixed surfaces
to control \(p_1\). Neither step requires a bound on \(b_2\).
For a two-torus action we recover the rank-one condition when
\(b_2=2\) and the cup product \(\mu\) is surjective. If the manifold
is also spin, its cubic is diagonal in a suitable rational basis.
We conclude with applications to fibrations over curves.

\subsection{Lifting quadratic relations}
Han, Li, Liu and Shen \cite[proof of Thm.~4.12]{Han} use a quadratic
relation to constrain the weights at circle fixed points. We lift all
quadratic relations, following \cite[Lem.~4.3]{Han}. At a suitable
fixed point the weights define a nonzero functional \(\lambda\)
with \(\lambda\otimes\lambda\) vanishing on \(\ker\mu\).
Poincaré duality then gives \(B_a=\lambda\otimes\lambda\) for some
\(a\in H^2(Y,\Q)\).

\begin{proof}[Proof of Theorem~\ref{polar}\textup{(i)}]
A root subgroup gives a nontrivial action of \(G=\SU(2)\) on \(Y\),
possibly with central kernel. We work over \(\Q\). Write
\(H^*(BG)=\Q[v]\) with \(\deg v=4\), using the same letter for the
pullback of \(v\). In the spectral sequence of the Borel fibration
\(Y\to Y_G\to BG\), the first positive base degree is four.
Thus every \(x\in H^2(Y)\) lifts uniquely to
\(\widetilde x\in H^2_G(Y)\). The kernel of
\(H^4_G(Y)\to H^4(Y)\) is spanned by \(v\), and \(H^5_G(Y)=0\)
since \(H^1(Y)=H^5(Y)=0\).

Every degree-three class also lifts. Indeed the only possible
differential on \(\alpha\in H^3(Y)\) is \(d_4\alpha=cv\).
Multiplying by a nonzero \(x\in H^2(Y)\) gives
\(0=d_4(x\alpha)=cxv\). The class \(xv\) is nonzero on the
fourth page, so \(c=0\). As \(b_3(Y)>0\), Poincaré duality gives
\(\alpha,\beta\in H^3(Y)\) with \(\int_Y\alpha\beta=1\).

If \(\sum_i x_i y_i=0\) for degree-two classes, then
\(\sum_i\widetilde x_i\widetilde y_i=cv\) for some \(c\in\Q\).
Multiply by \(\widetilde\alpha\widetilde\beta\) and integrate along
the fiber. The left side vanishes since
\(\widetilde x_i\widetilde\alpha\in H^5_G(Y)=0\), while the
right side integrates to \(cv\) in \(H^4(BG)\). Thus
\begin{equation}\label{liftrelations}
 \sum_i x_i y_i=0\quad\Longrightarrow\quad
 \sum_i\widetilde x_i\widetilde y_i=0 .
\end{equation}

Restrict to a maximal circle \(T\subset G\), and take \(u\) to be an
integral generator of \(H^2(BT,\Z)\). For \(p\in Y^T\) write
\(\widetilde x|_p=\lambda_p(x)u\). Some \(\lambda_p\) is nonzero.
Indeed, the circle acts nontrivially, so each fixed component
has real dimension less than six. Choose \(\omega\in H^2(Y,\Q)\)
with \(\int_Y\omega^3\ne0\). If all \(\lambda_p\) vanished,
its lift would restrict
on each component to an ordinary degree-two class, whose cube
vanishes there. The localization formula \cite{AB} would give \(\int_Y\omega^3=0\).
This argument also rules out an empty fixed set.

Choose \(p\) with \(\lambda=\lambda_p\ne0\). Put \(V=H^2(Y,\Q)\)
and write \(\mu:\Sym^2 V\to H^4(Y,\Q)\) for the cup product.
By \eqref{liftrelations}, \(\lambda\otimes\lambda\) vanishes on
\(\ker\mu\). It thus defines a rational functional on \(\im\mu\).
Extend this functional linearly to \(H^4(Y,\Q)\). Poincaré duality
represents the extension by a class \(a\in V\) satisfying
\[
                      \int_Y axy=\lambda(x)\lambda(y)
           \qquad (x,y\in V).
\]
The right side has rank one, so \(a\ne0\).
\end{proof}

\begin{rem}
Equivalently, the projective linear space of polars in
\(\PP(\Sym^2 V^*)\) meets the quadratic Veronese image of
\(\PP(V^*)\) in a rational point. The localization and duality arguments
apply to any nontrivial circle action with a linear choice of
rational degree-two lifts preserving all quadratic relations.
\end{rem}

\subsection{Fixed components and the first Pontryagin class}
To prove the second part of Theorem~\ref{polar}, we determine
which components can occur in the fixed set of the maximal circle.

\begin{prop}[Fixed components and normal weights]\label{fixedcomponents}
Assume the hypotheses of Theorem~\ref{polar} and surjectivity of
\(\mu\). Let \(T\) be a maximal circle of the root group
\(G=\SU(2)\) used above.
\begin{enumerate}[label=\textup{(\roman*)},leftmargin=*]
\item The fixed set \(Y^T\) consists of a surface \(\Sigma_g\) of
genus \(g=b_3(Y)/2\), \(s\) pairs of spheres and \(t\) pairs of
isolated points, with \(2s+t=b_2(Y)\). The Weyl involution exchanges
the members of each pair.
\item The positive normal weights are \(2,m\) on every fixed
surface, where \(m\) is the order of the principal stabilizer in \(G\).
\item When \(b_2(Y)=2\), the cubic is a sum of two scalar multiples
of cubes of linear forms in the four-point case, and has the form
\(\ell^2q\) for linear forms \(\ell,q\) in the two-sphere case.
\end{enumerate}
\end{prop}

\begin{proof}
\emph{The central component.}
Surjectivity and the nonzero cube imply that \(H^2(Y)\)
generates the even cohomology. Together with the degree-three
lifts above, this gives lifts of every ordinary class. After
restriction to \(T\), Leray--Hirsch shows that \(u\) and the
restrictions \(\xi_x\) of the classes \(\widetilde x\) generate
the even equivariant algebra.
Each \(\xi_x\) annihilates the odd equivariant module, since its
degree-three generators lift from \(G\) and \(H^5_G(Y)=0\).

On each connected component \(A\) of \(Y^T\) write
\[
                  \xi_x|_A=x|_A+\ell_A(x)u .
\]
By torus localization, inverting \(u\) identifies equivariant
cohomology with that of the fixed set. The functionals \(\ell_A\)
are distinct, since otherwise evaluation at two components would
agree on all generators and could not distinguish the component
idempotents. On each component the restrictions \(x|_A\)
generate its even cohomology, by setting \(u=1\).
When \(\ell_A\ne0\) some lift is a unit after localization, so
\(A\) has no odd cohomology. There is precisely one component
\(A_0\) with zero functional, because the full odd rank is
\(b_3(Y)>0\).

A Weyl element negates the functionals. It preserves \(A_0\)
and pairs all other components. On \(A_0\) it fixes the restrictions
of ordinary classes by connectedness of \(G\), hence preserves the
top class by even generation. Fixed components are orientable
using the complex structures on their normal planes from positive
circle weights. The Weyl element acts anti-complex-linearly on
the normal bundle of \(A_0\), so the complex normal rank must be
even by preservation of ambient and tangent orientation. It is
positive since the circle is nontrivial. Therefore \(A_0\) is
a surface. Its first Betti number is the entire odd rank
\(b_3(Y)\) of the fixed set.

Write \(A_0=\Sigma_g\). The equivariant degree-three lifts from
\(G\) restrict to a spanning set of \(uH^1(\Sigma_g,\Q)\) by
Leray--Hirsch and localization, since every other component has
zero odd cohomology. These restrictions are Weyl invariant.
Since the Weyl involution \(w\) negates \(u\), it acts by \(-1\) on
\(H^1(\Sigma_g,\Q)\). In particular \(w\) acts nontrivially on
\(\Sigma_g\) since \(g>0\).

\emph{The normal weights.}
On every component \(A\) choose a point moved by \(w\).
Its stabilizer in \(G\) is exactly \(T\), since every larger
closed subgroup containing \(T\) contains a representative of \(w\).
The orbit plane is normal to \(A\) and has weight two for the
circle in \(\SU(2)\). At such a point of \(\Sigma_g\) the slice
is \(\R^2\oplus\C_m\), where the first summand is trivial and
the second has positive weight \(m\). The stabilizer of a generic slice
vector is cyclic of order \(m\). By the slice and principal orbit
type theorems \cite[Ch.~IV]{Bredon}, this is the principal
stabilizer up to conjugacy.

A four-dimensional component would give a trivial slice
representation and hence principal stabilizer \(T\), a contradiction.
Thus every fixed surface has positive normal weights \(2,m\),
since the second weight is the order of the principal stabilizer. All surfaces other than \(\Sigma_g\)
are spheres since they have no odd cohomology. The even rank
of the fixed set is \(2+2b_2(Y)\) by localization, giving
\(2+4s+2t=2+2b_2(Y)\).

\emph{The cubic.}
In the fixed point formula for \(\int_Y \xi_x^3\) \cite{AB},
the central contribution
vanishes since \(x|_{A_0}^3=0\). A pair of points contributes a
constant times \(\ell(x)^3\). A pair of surfaces contributes
\(\ell(x)^2\) times a linear form, since the square of \(x|_A\)
is zero and the normal Euler denominators do not depend on \(x\).
\end{proof}

\begin{proof}[Proof of Theorem~\ref{polar}\textup{(ii)}]
For \(F^2=0\), equation~\eqref{liftrelations} gives
\(\ell_A(F)=0\) on every component. Thus \(\xi_F\) vanishes at
the isolated fixed points and restricts to \(F|_A\) on each
fixed surface. By Proposition~\ref{fixedcomponents}\textup{(i)--(ii)}
these are all the components, and the common normal weights give
\[
 p_1^T(TY)|_A=(4+m^2)u^2+u\eta_A,\qquad \eta_A\in H^2(A,\Q).
\]
The term \(u\eta_A\) disappears upon multiplication by \(F|_A\).
Thus \(p_1^T(TY)\xi_F\) and \((4+m^2)u^2\xi_F\) agree on the
fixed set, so localization gives
\[
 \int_Y p_1(Y)F
 =\int_Y p_1^T(TY)\,\xi_F
 =(4+m^2)u^2\int_Y\xi_F=0 ,
\]
where the last integral vanishes by degree.
\end{proof}

\begin{cor}[A square-zero class when \(b_2=2\)]\label{rigid}
Let \(Y\) be a closed connected oriented smooth six-manifold with
\(b_1=0\), \(b_2=2\) and \(b_3=2g>0\). Suppose \(H^2(Y,\Q)\)
has a basis \(F,H\) with \(F^2=0\) and \(FH^2\ne0\).
For every effective smooth \(\SO(3)\) action and maximal circle \(T\),
\[
       p_1(Y)F=0,\qquad Y^T\cong\Sigma_g\sqcup S^2\sqcup S^2,
       \qquad \ell_A(F)=0\quad\text{for all }A .
\]
If \(Y\) is spin, then \(\int_Y xyz\) is even for all
\(x,y,z\in H^2(Y,\Z)\). If in addition \(H^*(Y,\Z)\) is
torsion-free, then \(T\) acts semifreely and
\(\#Y^{\SO(3)}=2g+2\).
\end{cor}

\begin{proof}
\emph{The fixed surfaces.}
The classes \(FH,H^2\) are independent by pairing with \(F,H\),
so \(\mu\) is surjective and the cubic is nonzero.
Theorem~\ref{polar}\textup{(ii)} gives \(p_1(Y)F=0\), and
\eqref{liftrelations} gives \(\ell_A(F)=0\) for every \(A\).
In the four-point case of Proposition~\ref{fixedcomponents}\textup{(iii)}
both cubes evaluated on \(aH+bF\) would depend only on \(a\),
contradicting the term \(3a^2b\,FH^2\).

We now use the actual maximal circle in \(\SO(3)\) and its
primitive generator \(u\in H^2(BT,\Z)\). The double covering
of circles only rescales the rational parameter. The positive
normal weights on all three surfaces are now \(1,k\), where
\(k=m/2\). Orient each surface using the ambient orientation
and the complex orientation of its positive-weight normal bundle.

\emph{The spin condition.}
Represent \(w\) by a half-turn about an axis perpendicular to
that of \(T\). Its restriction to \(\Sigma_g\) is a nonidentity
orientation-preserving involution. For an invariant metric its
derivative at each fixed point is \(-I\). All fixed points have
index one, so the action on \(H^1\) computed above gives \(2g+2\)
fixed points by the Lefschetz formula. At each of these points
\(w\) is an antilinear involution on the complex normal two-plane.
Its fixed tangent space in \(Y\) therefore has real dimension two.

Suppose \(Y\) is spin. Every rotation preserves a chosen spin
structure by isotopy. The square of a lift of a half-turn to the
spin bundle is a constant deck transformation. Along a fixed
component of codimension \(2r\) it is \((-1)^r\), since a lift is,
up to sign, the Clifford product of \(2r\) orthonormal normal
vectors. For \(w\) the square is thus \(+1\). By conjugacy all
half-turns have fixed sets of pure codimension four, as effectiveness
excludes codimension zero. In particular \(k\) is odd, since
otherwise the half-turn in \(T\) would fix the weight-\(k\) plane.

\emph{Integral triple products.}
Every \(x\in H^2(Y,\Z)\) lifts to \(H^2_T(Y,\Z)\). The targets of
\(d_2,d_3\) in the Borel spectral sequence vanish because
\(H^1(Y,\Z)=H^3(BT,\Z)=0\). Subtract an integral
multiple of \(u\) to give the lift weight zero on \(\Sigma_g\).
Rationally this is \(\xi_x\), since two lifts differ by a multiple
of \(u\). In particular the normalized lifts are Weyl invariant
over \(\Q\).

For \(\int_Y\xi_x\xi_y\xi_z\) the central surface contributes zero.
The Weyl element exchanges the spheres and preserves their induced
orientations, being antilinear on the complex rank-two normal bundles.
Their contributions are interchanged by \(u\mapsto -u\), hence equal
since they have degree zero.
Each contribution lies in \(\Z[1/k]\), since on either sphere \(A\)
the equivariant Euler class is \(ku^2+u\gamma_A\) with
\(\gamma_A\in H^2(A,\Z)\). Since \(k\) is odd,
\(\int_Y xyz\in 2\Z[1/k]\cap\Z=2\Z\).

\emph{Group-fixed points and semifreeness.}
Assume now that the integral cohomology is torsion-free. For a prime
\(p\) let \(C_p\subset T\) have order \(p\). The three surfaces
are components of \(Y^{C_2}\) by equality of dimensions. Their
total mod-two Betti number \(2g+6\) equals that of \(Y\), so the
Smith inequality \cite[Ch.~III]{Bredon} gives \(Y^{C_2}=Y^T\).
The same holds for every conjugate circle. Each of the \(2g+2\)
points above is therefore fixed both by \(T\) and by the circle
containing \(w\). These circles generate \(\SO(3)\). Conversely
every group-fixed point is among these points.

At such a point the tangent representation is
\(\R^3\oplus\R^3\) with the two standard actions. Indeed there
is no trivial summand, and the nontrivial irreducible real
representations of \(\SO(3)\) have dimensions \(3,5,7,\ldots\).
Thus \(k=1\) on \(\Sigma_g\), hence on all three surfaces.
They are now components of \(Y^{C_p}\) for every prime \(p\).
Smith's inequality over \(\F_p\) again gives \(Y^{C_p}=Y^T\),
proving semifreeness.
\end{proof}

On \(X\) take \(H=\Theta\) and \(g=3\). Thus the eight group-fixed
points and the semifree circle with fixed set
\(\Sigma_3\sqcup S^2\sqcup S^2\) are forced for every such action.

\subsection{Two-torus actions and rationality}\label{sec:torusrank}

\begin{prop}\label{torusrank}
Let \(Y\) satisfy the manifold hypotheses of Theorem~\ref{polar}\textup{(i)}.
Suppose \(b_2(Y)=2\) and \(\mu\) is surjective. If a two-torus
acts smoothly and effectively on \(Y\), the cubic has a rank-one
polar over \(\Q\).
\end{prop}

\begin{proof}
Write \(K=T^2\) and \(H^*(BK,\Q)=\Q[u,v]\), with both generators
in degree two. All degree-two classes of \(Y\) lift since
\(H^1(Y)=H^3(BK)=0\). For \(\alpha\in H^3(Y)\), the differential
\(d_2\alpha\in H^2(BK)\otimes H^2(Y)\) is annihilated by every
\(x\in H^2(Y)\), since \(x\alpha=0\). Each coefficient therefore
pairs trivially with all products \(xy\), hence vanishes by
surjectivity and duality. Even classes lift by generation, so
\(d_2=0\) throughout. Odd base degrees vanish, and \(d_4\alpha=0\)
by the same multiplication argument as in Theorem~\ref{polar}\textup{(i)}.
Thus all classes lift and Leray--Hirsch applies.

Take degree-three lifts with product integrating to one. On some
component \(A\) of \(Y^K\) this product restricts nontrivially by
localization. Both odd factors have positive ordinary degree there.
If \(H^2(Y)\to H^2(A)\) were zero, every degree-two lift would
restrict to a base class. By even generation over \(\Q[u,v]\) so
would the product, a contradiction.

Choose a linear lifting \(x\mapsto\widehat x\) in degree two,
subtracting base classes so that \(\widehat x|_A=x|_A\).
There is just one quadratic relation \(Q\) up to scale, since
\(\dim\Sym^2 H^2(Y)=3\) and \(b_4=2\). Substituting the lifts
in this relation gives
\[
            \widehat Q=u\widehat x+v\widehat y+c(u,v)
\]
by Leray--Hirsch, with \(c\) quadratic. Restricting to \(A\)
gives \(c=0\) and \(x|_A=y|_A=0\). The restriction kernel in
degree two has dimension at most one, so \(x,y\) are dependent.
Thus \(\widehat Q\) is a single lift times a rational linear
form in \(u,v\). Its kernel contains an integral direction, giving
a circle in \(K\) on which \(\widehat Q\) vanishes. This circle acts
nontrivially by effectiveness, and the restricted lifts preserve
every quadratic relation.
The last part of the proof of Theorem~\ref{polar}\textup{(i)} applies.
\end{proof}

\begin{example}[Real and rational polars]\label{realpolars}
Let \(Y_m\) be the blow-up of \(\PP^3\) along a smooth curve
of bidegree \((m,m+1)\) on a smooth quadric, with \(m\ge3\).
The cubic of \(Y_m\) has two real rank-one directions and no
rational one. In particular every compact connected Lie group
acting smoothly and effectively on \(Y_m\) has dimension at most one.

Indeed the curve has degree \(d=2m+1\) and genus \(g=m(m-1)\)
by adjunction. Put \(h=4d+2g-2\). The blow-up formula gives \(b_1=0\), \(b_3=2g\)
and \(H^2(Y_m,\Q)=\Q H\oplus\Q E\), with \(H\) the pullback of
a hyperplane and \(E\) the exceptional divisor. The intersection
numbers \cite[proof of Lem.~2.4]{BL} are
\[
 H^3=1,\qquad H^2E=0,\qquad HE^2=-d,\qquad E^3=-h.
\]
Thus
\[
 B_{aH+bE}=\begin{pmatrix}a&-db\\-db&-da-hb\end{pmatrix},
 \qquad
 \disc(\det B)=h^2-4d^3
 =4m^2\big((m-1)^2-2\big).
\]
The discriminant is positive and nonsquare since
\((m-2)^2<(m-1)^2-2<(m-1)^2\). The first row never vanishes
at a projective point, so both roots give rank one. Theorem~\ref{polar}\textup{(i)}
and Proposition~\ref{torusrank} now give the assertion about actions.

\end{example}

\subsection{Two-torus actions on spin six-manifolds}\label{sec:spinrank}

For an effective two-torus action on a spin manifold we can say
more about the class defining the rank-one polar.

\begin{prop}\label{spinrank}
Let \(Y\) be a closed connected oriented smooth spin six-manifold
with \(b_1=0\), \(b_2=2\) and \(b_3>0\). Suppose the rational cup product
\(\mu:\Sym^2 H^2(Y,\Q)\to H^4(Y,\Q)\) is surjective. If a two-torus
acts smoothly and effectively on \(Y\), no nonzero rational
degree-two class has square zero. In fact the cubic in suitable
rational coordinates is \(c_1s^3+c_2t^3\), with \(c_1c_2\ne0\).
\end{prop}

\begin{proof}
Suppose \(K=T^2\) acts effectively and \(0\ne F\in H^2(Y,\Q)\)
satisfies \(F^2=0\). Complete \(F\) to a basis \(F,H\).
Surjectivity and duality give \(\int_Y FH^2\ne0\), since otherwise
\(F\) would pair trivially with every product. Conversely this
nonvanishing together with \(F^2=0\) already implies surjectivity,
as \(FH,H^2\) are then independent.

\emph{Restrictions to fixed components.}
By the first paragraph of the proof of Proposition~\ref{torusrank},
all ordinary classes lift to \(K\)-equivariant cohomology over
\(\Q\). For each subtorus \(L\subseteq K\), restriction of the
lifts gives Leray--Hirsch for \(L\). Since monomials in \(F,H\)
span the ordinary even cohomology, their lifts generate the even
equivariant algebra over \(H^*(BL)\).

After tensoring with the fraction field of \(H^*(BL,\Q)\),
localization identifies this algebra with the even cohomology
of \(Y^L\) over that field \cite[Lem.~1]{BV}. On a component
\(D\subset Y^L\) each lifted generator restricts to its ordinary
restriction plus a scalar in the field. Subtracting the scalars
shows that \(F|_D,H|_D\) generate the even cohomology of \(D\).
Thus \(H^2(Y,\Q)\to H^2(D,\Q)\) is onto, since extending scalars
does not change rank. The pair of evaluations of the lifts at
a point of \(D\) also distinguishes \(D\) from every other
component. Otherwise every element of the localized even algebra
would take the same value on both, contrary to the existence of
the component idempotents.

For \(L=K\), localization gives total even Betti number six and
total odd Betti number \(b_3(Y)>0\) on \(Y^K\). At a fixed point
the tangent representation is faithful by an invariant metric.
Thus the components are points and surfaces, and at least one
surface occurs. Along any such surface \(A\) the two normal
characters form an integral basis of the character lattice of
\(K\). Their kernels \(L_1,L_2\) are complementary circles.
Let \(D_i\) be the component of \(Y^{L_i}\) containing \(A\).
It is a closed oriented four-manifold, with normal orientation
given by the circle. Moreover
\[
                         D_1\cap D_2=A .
\]
Indeed any point in the intersection is fixed by \(K\). Its
evaluations on the lifts of \(F,H\) agree with those at \(A\)
after restriction to each \(L_i\), by connectedness of \(D_i\).
Together the two restrictions determine a degree-two class on
\(BK\). Component separation now gives the equality.

\emph{The four-dimensional components.}
Write \(D=D_i\) and \(d=\PD[D]\in H^2(Y,\Z)\).
Even generation and \(H^4(D,\Q)\ne0\) give \(1\le b_2(D)\le2\).
If \(b_2(D)=1\), the intersection form is nondegenerate of rank
one, so \(F|_D=0\). Hence \(\int_Y dFH=0\), forcing \(d\in\Q F\)
rationally and \(\int_Y d^3=0\).

On the other hand \(d|_D=e(\nu_D)\) reduces to \(w_2(TD)\)
modulo two, since \(Y\) is spin. By the Wu formula it is
characteristic for the unimodular intersection form on
\(H^2(D,\Z)\) modulo torsion. In rank one a generator has
square \(\pm1\), so a characteristic vector is an odd multiple
of the generator. Thus \(\int_D(d|_D)^2=\int_Y d^3\) is odd,
a contradiction. Both restrictions to \(D_1,D_2\) in degree
two are therefore rational isomorphisms.

\emph{A second fixed surface in each \(D_i\).}
Normalize linear lifts to have zero evaluation at \(A\), and
take \(u,v\) dual to the two circle factors \(L_1,L_2\).
As in Proposition~\ref{torusrank}, \(F^2=0\) gives
\[
                  \widehat F^2=u\widehat x+v\widehat y
                  \qquad (x,y\in H^2(Y,\Q)).
\]
Restrict to \(L_1\) and then to \(D_1\). All the lifts now have
zero weight there by connectedness and the normalization at \(A\).
Thus \(0=(F|_{D_1})^2=u\,x|_{D_1}\), giving \(x=0\).
The other circle gives \(y=0\). Consequently \(\widehat F^2=0\)
and \(\widehat F\) evaluates to zero at every \(K\)-fixed point.

On \(D_i\) the restrictions of \(F,H\) form a basis, so
\(\int_{D_i} FH\ne0\) by nondegeneracy and \(F^2=0\).
Localize \(\widehat F\widehat H\) on \(D_i\) for the complementary
circle. Its fixed set is \(D_i\cap Y^K\). The product vanishes on
\(A\) by normalization and dimension, and at every isolated fixed
point by the vanishing of the evaluation of \(\widehat F\).
The nonzero integral therefore requires another fixed surface.

\emph{The spin contradiction.}
Since \(D_1\cap D_2=A\), the two other surfaces \(B\subset D_1\)
and \(C\subset D_2\) are distinct. These three surfaces exhaust
the total even Betti number six. Repeat the argument with lifts
normalized at \(B\). One incident four-manifold is \(D_1\).
The other meets \(D_1\) only in \(B\), so its second surface
must be \(C\). Thus we have a triangle. Label each edge by the
primitive character whose kernel fixes its four-manifold. Up to
sign, this is the character of the normal plane of either end
surface inside that four-manifold.

Let \(\alpha,\beta,\gamma\in H^2(BK,\F_2)\) be the three labels
modulo two. Since \(w_2(TY)=0\), the equivariant class
\(w_2^K(TY)\) comes from \(H^2(BK,\F_2)\). Indeed the only other
possible filtration term in the kernel of restriction to \(Y\)
in degree two has base degree one and vanishes
\cite[proof of Lem.~4.12]{Wiemeler}. At a fixed point this
class is the sum of the two normal characters modulo two.
The three restrictions therefore give
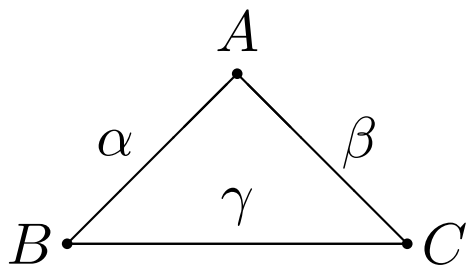
\[
 \vcenter{\hbox{\setlength{\unitlength}{1pt}%
 \begin{picture}(84,50)
 \linethickness{.45pt}
 \put(10,5){\line(1,0){64}}
 \put(10,5){\line(1,1){32}}
 \put(74,5){\line(-1,1){32}}
 \put(42,37){\circle*{2.4}}\put(42,45){\makebox(0,0){\(A\)}}
 \put(10,5){\circle*{2.4}}\put(3,5){\makebox(0,0){\(B\)}}
 \put(74,5){\circle*{2.4}}\put(81,5){\makebox(0,0){\(C\)}}
 \put(19,24){\makebox(0,0){\(\alpha\)}}
 \put(65,24){\makebox(0,0){\(\beta\)}}
 \put(42,12){\makebox(0,0){\(\gamma\)}}
 \end{picture}}}
 \qquad
 \alpha+\beta=\alpha+\gamma=\beta+\gamma .
\]
All three labels coincide, contradicting the independence of
the two incident labels at each vertex.

Finally, surjectivity and duality ensure that the cubic is
nonzero. Proposition~\ref{torusrank} supplies a rank-one polar
\(B_a\). Since \(a^2\ne0\), \(a\) lies outside its kernel.
A generator \(h\) of the kernel satisfies \(ah=0\) by duality.
In the basis \(a,h\) the two mixed terms vanish and neither
cube is zero, again by surjectivity and duality.
\end{proof}

\subsection{Fibrations over curves}

\begin{cor}[Obstructions for fibered Calabi--Yau threefolds]\label{fibers}
Let \(Y\) be a compact connected Kähler threefold with
\(c_1(Y)=0\) in real cohomology and \(b_1(Y)=0\). Suppose
\(f:Y\to B\) is a surjective holomorphic map with connected
fibers onto a smooth compact curve.
\begin{enumerate}[label=\textup{(\roman*)},leftmargin=*]
\item If \(b_2(Y)=2\), then \(Y\) admits no effective smooth
\(T^2\) action.
\item If the general fiber is a K3 surface, every compact connected
Lie group acting smoothly and effectively on \(Y\) is a torus.
If also \(b_2(Y)=2\), its dimension is at most one.
\end{enumerate}
The action need not preserve \(f\).
\end{cor}

\begin{proof}
Riemann--Roch gives \(\chi(\OO_Y)=\tfrac1{24}\int_Y c_1c_2=0\).
Since \(b_1=0\), we have \(h^{0,3}=1+h^{0,2}>0\).
A nonzero section of \(K_Y\) has no zeros, as its divisor has
degree zero against the square of a Kähler class. Thus \(K_Y\)
is trivial, \(Y\) is spin and \(b_3(Y)\ge2\).

Let \(S\) be a fiber over a regular value and \(F=f^*[\mathrm{pt}]\)
its dual class. For any Kähler class \(\omega\),
\[
              F^2=0,\qquad \int_Y F\omega^2=\int_S\omega^2>0 .
\]
Thus \(F\ne0\), and \(FH^2>0\) for any rational class \(H\)
sufficiently close to \(\omega\). Hard Lefschetz gives surjectivity
of \(\mu\), so Proposition~\ref{spinrank} proves \textup{(i)}.

Since \(p_1(Y)=-2c_2(Y)\) and \(S\) has trivial normal bundle, we obtain
\[
           \int_Y p_1(Y)F=-2\int_S c_2(S)=-2e(S).
\]
Theorem~\ref{polar}\textup{(ii)} forces this number to vanish if a compact
connected nonabelian Lie group acts smoothly and effectively on \(Y\).
For a K3 surface, \(e(S)=24\) by Noether's formula, so the pairing is
\(-48\). Thus only tori can act, and \textup{(i)} gives the dimension
bound when \(b_2=2\).
\end{proof}

For an abelian surface \(e(S)=0\). Theorem~\ref{main} realizes an
effective \(\SO(3)\) action in this case.

\section{The ordinary flop and the change in symmetry}\label{sec:flop}

\subsection{The exceptional locus}

Recall that the Abel embedding of Proposition~\ref{jac} identifies
\(S\) with \(\Theta\subset X\) and \(W\) with the zero section.
The exponential sequence and Proposition~\ref{top} give
\[
 \Pic(X)=\Z\Theta\oplus\Z F,\qquad
 \Theta^3=\Theta^2 F=2,\qquad F^2=0 .
\]
To construct the flop in Theorem~\ref{flop}, we determine
the curves on which \(\Theta\) has degree zero.

\begin{thm}\label{exceptional}
The nef cone of \(X\) is generated by \(F,\Theta\). A sufficiently
divisible positive multiple of \(\Theta\) defines a small contraction
with exceptional locus precisely \(W\). The normal bundle of this curve in \(X\) is
\(\OO(-1)^{\oplus2}\).
\end{thm}

\begin{proof}
The normal bundle of \(W\) in \(X\) is \(R^1 f_*\OO_S=\OO(-1)^{\oplus2}\)
by translation on the group scheme. Write \(B_i\) for the elliptic
component disjoint from \(W\) in the \(i\)-th separating fiber.
The diagonal has square \(2-6=-4\) after the blowups, so the
ramification curve \(W\) has square \(-2\) on \(S\). It avoids
the six curves contracted on passing to \(S\). We have
\[
   W C=1,\quad C^2=C B_i=W B_i=0,\qquad B_i B_j=-\delta_{ij}.
\]
These eight classes form a basis of \(\Pic(S)\). Indeed the
vanishing-cycle calculation in Lemma~\ref{span} applied at
every prime gives \(H_1(S,\Z)=0\). Since \(b_2(S)=8\) and
\(p_g=q=0\), the exponential sequence, duality and the unimodular
intersection matrix give the assertion. Pairing with this basis yields
\[
                      K_S=2W+4C-\sum_i B_i .
\]
There is only one section of \(f\). Every section is linearly
equivalent to \(W\) on the generic fiber by this basis, and a
genus-two curve has no pencil of degree one.

The surface is minimal of general type, so \(K_S\) is nef. By
adjunction \(\Theta|_\Theta=K_S\). Hence \(\Theta\) is nef, and
big since \(\Theta^3=2\). The base point free theorem gives
semiampleness since \(K_X=0\). We have \(\Theta W=0\) and
\(FW=1\). As \(F\) is nef with \(F^2=0\), these are the two
boundary rays of the rank-two nef cone.

Suppose a curve other than \(W\) on \(S\) has canonical degree
zero. It must be horizontal of degree \(m>0\), with class
\(mW+bC-\sum n_i B_i\). Intersection with \(W\) gives \(b\ge2m\),
and intersection with the fiber components gives
\(0\le n_i\le m\). By Hodge index and adjunction the curve has
square \(-2\). Thus
\[
      \sum n_i=2b,\qquad
      2m^2-2=\sum n_i(m-n_i)\le\tfrac32 m^2 .
\]
Hence \(m\le2\). Equality at \(m=2\) would give \(n_i=1\) for
each \(i\), so \(b=3<4\). The remaining case \(m=1\) would be
another section. This proves uniqueness on \(S\). An additional
contracted curve must therefore be disjoint from \(\Theta\).
It would be horizontal, since no curve pairs trivially with both
generators of the Picard group.
Proposition~\ref{horizontal} in Appendix~\ref{app:theta} excludes
such a horizontal curve by constructing regular functions on
\(X\setminus\Theta\). Thus a sufficiently divisible multiple of
\(\Theta\) contracts precisely \(W\). Its Stein factorization is
birational since \(\Theta\) is big, and the contraction is small.
\end{proof}

\subsection{Flopping the zero section}

\begin{proof}[Proof of Theorem~\ref{flop}]
\emph{Groups acting on \(X\).}
By Corollary~\ref{fibers}\textup{(i)} applied to the Jacobian fibration,
a nontrivial compact connected Lie group acting smoothly and effectively
on \(X\) has rank one. Thus it is \(S^1\), \(\SU(2)\) or \(\SO(3)\).
Han, Li, Liu and Shen \cite[Theorem~E]{Han} exclude \(\SU(2)\).
Theorem~\ref{main} and restriction to a maximal circle realize the other two.

\emph{The flop and the obstruction on \(X^+\).}
The contraction of Theorem~\ref{exceptional} is small and
\(K_X\)-trivial. Take the negative of an ample Cartier divisor
on \(X\) as a relatively antiample divisor. The projective flop
exists by \cite[Thm.~3.30]{CHNP}. The local model is the ordinary flop of a
\((-1,-1)\)-curve \cite{Atiyah}. Blowing up \(W\) gives exceptional
divisor \(E\simeq\PP^1\times\PP^1\) with normal
\(\OO(-1,-1)\), contracted in the other ruling on \(X^+\).
The canonical bundle remains trivial by extension across
codimension two. Removing the exceptional curves leaves the
fundamental groups unchanged by general position. The integral
blow-up formula adds \(H^{k-2}(\PP^1,\Z)\) in degree \(k\) on
either side. Hence \(X^+\) has torsion-free cohomology and the same
Betti numbers as \(X\). Holonomy and Hodge numbers follow as in
Proposition~\ref{top}.

Let \(p,q\) be the blowup maps to \(X,X^+\). For \(L=a\Theta+bF\)
we have \(LW=b\). The strict transform satisfies
\(q^*L^+=p^*L+bE\) by evaluation on a curve of the other ruling.
Since \((p^*L)^2 E=0,\ p^*L E^2=-b,\ E^3=2\), we obtain
\[
      (L^+)^3=2a^3+6a^2 b-b^3,\qquad
      B_{L^+}=\begin{pmatrix}2a+2b&2a\\ 2a&-b\end{pmatrix}.
\]
Its determinant is \(-2(2a^2+ab+b^2)\), strictly negative at
every nonzero real class. Since \(b_2(X^+)=2\) and \(b_3(X^+)=6\),
Theorem~\ref{polar}\textup{(i)} excludes effective nonabelian actions and
Proposition~\ref{torusrank} excludes effective two-torus actions.
Thus among nontrivial compact connected groups only the circle
can act effectively.
One can also see the obstruction directly in the quadratic relation
\((2\Theta^+-F^+)^2+7(F^+)^2=0\), which forces both fixed-point
weights to vanish whenever the relation lifts.

\emph{Existence of a circle action.}
We compute the remaining Wall invariant. Pullback to the common
blow-up preserves the Euler characteristic of a line bundle,
since the structure sheaf has no higher direct images under
either blow-up map.
For \(\Theta\) the two pullbacks agree. For \(F\) their difference
is \(E\), and \(\OO_E(p^*F+E)\simeq\OO_E(0,-1)\) is acyclic, taking
the first factor of \(E\) along \(W\). Hence
\(\chi(\OO_{X^+}(L^+))=\chi(\OO_X(L))\) for \(L=\Theta,F\).
Riemann--Roch gives \(12\chi(\OO(L))=2L^3+c_2 L\), so
\(c_2(X^+)\Theta^+=8\) and \(c_2(X^+)F^+=2\).
Since \(p_1=-2c_2\) and strict transform identifies the Picard
groups, in the integral basis \(A=\Theta^+-2F^+\), \(B=F^+\) we get
\[
  (xA+yB)^3=2(x-y)^3-4x^3+y^3,\qquad
  p_1(X^+)(xA+yB)=-8x-4y .
\]

Use the construction of Han, Li, Liu and Shen
\cite[Props.~A.1--A.2 and (A.6)]{Han} with an oriented three-component
surface link in \(S^5\) of genera \(3,0,0\) and linking numbers
\((\ell_{12},\ell_{13},\ell_{23})=(-2,4,-1)\).
Such a link is obtained by tubing together signed Hopf links of
two-spheres by component label and adding three handles to the
first component in a ball \cite[\S A.1.3]{Han}.
Their simply connected spin six-manifold has torsion-free homology,
\(b_3=2(3+0+0)=6\) and a semifree circle action fixing the three
surfaces. In their meridian coordinates \((x,y,0)\) the cubic is
\(-\ell_{12}(x-y)^3-\ell_{13}x^3-\ell_{23}y^3\), and the
Pontryagin pairing is \(-4(\ell_{12}(x-y)+\ell_{13}x+\ell_{23}y)\).
These are precisely the two forms above. Wall's theorem
\cite[Thm.~5]{Wall} transports the action to \(X^+\).
\end{proof}

\begin{rem}
Only the sum of the genera enters this calculation. Thus on \(X^+\)
one can also realize fixed surfaces of genera \(2,1,0\) or \(1,1,1\).
For \(3,0,0\) the fixed set is diffeomorphic to that of the maximal
circle on \(X\) in Corollary~\ref{rigid}. This comparison makes no
equivariance assumption on the flop.
\end{rem}

\subsection{The fundamental group of the theta surface}\label{sec:simple}

The proof of Theorem~\ref{main} used the vanishing of
\(H^1(S,\F_{11})\) in \eqref{eleven}. The contraction of
Theorem~\ref{exceptional} gives a stronger conclusion.

\begin{prop}\label{simple}
The numerical Campedelli surface \(S\) is simply connected.
In particular \(f:S\to\PP^1\) is a holomorphic genus-two Lefschetz
fibration of type \((8,6)\) on a simply connected minimal surface of
general type.
\end{prop}

\begin{proof}
Let \(\varphi:X\to Z\) be the contraction with connected fibers
given by a sufficiently high multiple of \(\Theta\). It is
birational by bigness and has normal target. Choose \(m\) with
\(m\Theta=\varphi^*H\) for \(H\) very ample on \(Z\). The section
cutting out \(m\Theta\) descends since
\(\varphi_*\OO_X=\OO_Z\). Its hyperplane contains \(\varphi(W)\),
the only point with a positive-dimensional fiber. Consequently
\(X\setminus\Theta\) is isomorphic to the complement of that
hyperplane in \(Z\), a smooth affine threefold.

We give the relative Morse argument following \cite[\S7]{Milnor}.
Choose homogeneous coordinates \(s_0,\ldots,s_N\) on the embedding
by \(H\) with \(s_0\) cutting out the distinguished hyperplane.
On the complement the function
\[
                    \psi=1+\sum_{j=1}^N |s_j/s_0|^2
\]
is a proper strictly plurisubharmonic exhaustion. In a holomorphic
coordinate \(z\) transverse to \(\Theta\) its logarithm is
\(-2m\log|z|+\eta\) with \(\eta\) smooth, since the pulled-back
sections have no common zero. Thus there are no critical points
sufficiently near \(\Theta\). A high superlevel set completed by
\(\Theta\) is a tubular neighborhood. Indeed the radial derivative
in normal disk coordinates is strictly negative near the zero
section and the high level is a radial graph.

Perturb inside a compact subset to a Morse exhaustion, preserving
strict plurisubharmonicity. Each critical point has real index at
most three. A larger negative subspace would contain a complex line
and contradict positivity of the Levi form. Building \(X\) from the
tubular neighborhood in order of decreasing \(\psi\) therefore
adds only handles of index at least three. Thus
\(\pi_1(S)\simeq\pi_1(X)=1\).
\end{proof}

Weng \cite[Thm.~1 and Prop.~3]{Weng} also constructs genus-two
fibrations on numerical Campedelli surfaces from double covers
of \(\PP^1\times\PP^1\) with twelve quadruple points. In the first
construction there are four horizontal branch components and the
algebraic fundamental group has nontrivial two-torsion. Here the
horizontal branch consists of the diagonal and an irreducible
quintic (Appendix~\ref{app:monodromy}). Calabri, Mendes Lopes
and Pardini \cite[\S3.5 and Example~2]{CMP} describe a genus-two
pencil on a numerical Campedelli surface with fundamental group
\((\Z/3)^2\).

Baykur and Korkmaz \cite[Thm.~16 and Remark~19]{BK} ask for a
holomorphic counterpart of their genus-two Lefschetz fibration with
\(c_1^2=2\). Proposition~\ref{simple} realizes the numerical type
in their question. We do not establish equivalence with their
particular symplectic Lefschetz fibration.

\subsection*{Reproducibility}
The finite data for the proofs are in Section~\ref{sec:mon} and
Appendices~\ref{app:cert}, \ref{app:family} and \ref{app:theta}.
The accompanying verification package (version 1.6) includes
two standard Python programs to check these data, independent
SageMath checks, and a separate account of the search and point
counts at \(11\). The proofs require no repetition of the search.

\subsection*{Further questions}
For fixed \(b_3\), which integral cubics and first Pontryagin
functionals occur together on simply connected Calabi--Yau
threefolds with torsion-free cohomology and an effective smooth
\(\SO(3)\) action? Theorem~\ref{polar} constrains the cubic and forces \(p_1\) to annihilate
every rational square-zero class. When \(b_2=2\) and such a
nonzero class exists, Corollary~\ref{rigid} also forces every
integral triple product to be even.

Both sides of our flop admit semifree circle actions. Can a single
ordinary flop of a Calabi--Yau threefold with a nontrivial smooth
circle action produce one with no such action?

For effective smooth \(\SU(2)\) actions on simply connected
Calabi--Yau manifolds of full special unitary holonomy, the first
complex dimension left open by \cite[Theorems~D and~E]{Han} is
seven. Does such an action exist on a sevenfold of full holonomy
\(\SU(7)\)?

\clearpage
\appendix
\numberwithin{equation}{section}
\renewcommand{\theHthm}{app.\Alph{section}.\arabic{thm}}
\renewcommand{\theHequation}{app.\Alph{section}.\arabic{equation}}
\begin{center}
  {\large\scshape Appendices}
\end{center}
\noindent
Appendix~\ref{app:cert} supplies the finite data and lifting
argument for Section~\ref{sec:surface}. Appendices~\ref{app:monodromy}
and~\ref{app:family} describe the finite monodromy images and the
local family. Appendix~\ref{app:theta} completes the proof of the
theta contraction.

\section{The branch configuration and its lift}\label{app:cert}

We prove Lemma~\ref{lift} and give an independent check of
\eqref{eleven}. We use the coordinates of Section~\ref{sec:lift}.

\subsection{The finite data}

We found the configuration by a search over \(k=\F_{11}\).
For a Frobenius orbit of degree \(d\) among the six marked parameters,
the off-diagonal coordinate has \(11^d\) choices in
\(\PP^1(\F_{11^d})\). The orbit lengths \(3,2,1\) give \(11^6\)
tuples. For each tuple the multiplicity conditions are linear
in the 48 coefficients of the quintic. We need only the following
solution.

Put \(Q(x,t)=\sum_{i=0}^{5}\sum_{j=0}^{7}
c_{ij}x^it^j\), with coefficient matrix
\begin{equation}\label{coeff}
 (c_{ij})=
 \begin{pmatrix}
 7&10&4&3&3&5&6&7\\
 10&7&2&3&5&8&9&6\\
 3&10&4&1&8&7&4&8\\
 3&10&10&7&0&1&0&6\\
 0&9&4&10&0&2&3&0\\
 8&5&3&7&8&1&0&0
 \end{pmatrix}.
\end{equation}
The parameters and the off-diagonal coordinates are specified by
the following monic polynomials \(g\) and polynomials \(r\) of
degree less than \(\deg g\). In the first two rows \(t_i\) is a root
of \(g\) and \(r_i=r(t_i)\).
\begin{equation}\label{orbits}
\begin{array}{c|c|c}
\text{base coordinate}&g&r\\ \hline
t&t^3+7t^2+1&7t^2+7\\
t&t^2+6t+2&9t+9\\
s=1/t&s&2
\end{array}
\end{equation}
In the last row the diagonal uses \(1/x=s\) and the off-diagonal
point uses \(x=2\). In local equations at infinity we always
homogenize to the full bidegree before changing charts.

Let \(h=(t^3+7t^2+1)(t^2+6t+2)\), interpreted as a binary form of
degree six with one further zero at infinity. Direct calculation gives
\begin{align}
 Q(t,t)&=-h(t)^2,\label{diag}\\
 \disc_x Q&=2h(t)^8(t+4)D_7(t),\label{discr}\\
 D_7(t)&=t^7+4t^6+4t^5+9t^4+5t^3+8t^2+8t+10.\nonumber
\end{align}
The discriminant is that of a binary quintic, of degree \(56\) in
the homogeneous base variables. The cubic and quadratic in \(h\)
and the septic \(D_7\) are irreducible. The residual octic is
square-free and coprime to the six marked parameters.
For the irreducibility test, each of these three polynomials
\(f\), of prime degree \(d\), satisfies
\(\gcd(f,t^{11}-t)=1\) and \(t^{11^d}\equiv t\bmod f\).
The latter congruence follows by repeated eleventh powers in
\(k[t]/(f)\).

\subsection{The equations and the lifting minor}

Order the 48 coefficients \(c_{ij}\) lexicographically by \((i,j)\),
starting with \(c_{00},c_{01},\ldots,c_{07}\), followed by each
pair \((g,r)\) in row order, with increasing powers within each
polynomial and the leading monic coefficient of \(g\) omitted.
This gives 60 variables. In the last row allow \(g=s+g_0\) to vary.
The first marked point uses the diagonal in each chart. For the
second use \(x=r\). Denote the local base coordinate by \(v\), the
local horizontal coordinate by \(u\), and the local equation by \(q\).
At either specified point \(u=u_0(v)\) form the polynomial
\[
 L_{ab}(v)=[X^aT^b]\,q(u_0(v)+X,v+T).
\]
In this coefficient extraction \(u_0(v)\) is held fixed when varying
\(T\). Use the coefficients of the remainder of \(L_{ab}\) modulo
\(g\), for \(a+b<m\), where \(m=2\) at the first point and \(m=3\)
at the second. These are \(6(3+6)=54\) integral equations.

\begin{proof}[Proof of Lemma~\ref{lift}]
All 54 remainders vanish at \eqref{coeff}--\eqref{orbits}.
Order the equations first by the rows of \eqref{orbits}, then by
\(m=2,3\), then lexicographically by \((a,b)\), and finally by
increasing coefficient index. Numbering the columns from zero, delete
columns \(45,55,56,57,58,59\) from the Jacobian to obtain a square
matrix \(J_0\) of order 54. If \(L=gB\) at the given point, the
differential of its remainder is
\[
                \delta L-B\,\delta g\pmod g .
\]
For the off-diagonal point the contribution of \(\delta r\) to
\(\delta L_{ab}\) is \((a+1)L_{a+1,b}\delta r\).
In the column for a monomial \(u^i v^j\) in the local chart,
the jet before reduction is
\(\binom ia\binom jb u_0(v)^{i-a}v^{j-b}\), interpreted as zero
if \(i<a\) or \(j<b\).

For clarity we record intermediate determinants. In elimination
from left to right, interchange the current row with the first
available row having a nonzero entry in the current column.
Clear entries below the pivot by subtracting row multiples.
Let \(D_j\) be the product of the first \(j\) pivots times the
sign of the row permutation up to that step. Over \(k\) this gives
\begin{equation}\label{pivots}
\begin{array}{c|rrrrrrr}
j&9&18&27&36&45&47&54\\\hline
D_j(J_0)&2&1&2&8&3&8&7
\end{array}
\end{equation}
Thus \(\det J_0=7\ne0\) in \(k\).

At order \(m\) the polynomials
\(\sum_{a=0}^m L_{a,m-a}z^a\bmod g\) have degree \(m\) and
nonzero discriminant. For \(m=2\) they do not vanish at \(z=1\).
For \eqref{discr} the \(9\times9\)
Sylvester determinant of \(Q,Q_x\) is \(([x^5]Q)\disc_x Q\).
Cancel the leading coefficient in \(k[t]\) before specializing.

Fix the six dropped coordinates at the displayed integer
representatives. Multivariate Hensel lifting gives a solution of the
remaining square system over \(\Z_{11}\). The same minor is invertible
over \(\Q_{11}\), so the point is isolated in the generic fiber.
Its coordinates are algebraic over \(\Q\) by the Jacobian criterion.
Take \(K\) generated by these coordinates. The selected completion
is \(\Q_{11}\), with residue field \(k\).

In the lift the six parameters and the ordinary tangent cones
retain the indicated properties. Each fiber there meets the quintic
in two and three branches respectively, exhausting degree five.
Differences within each cluster vanish to first order in the base
parameter. Thus the discriminant vanishes to order
\(2\binom22+2\binom32=8\) at each marked fiber.
This calculation may be made after moving infinity away from both
points in the horizontal coordinate. Dividing by the eighth power of
the lifted degree-six form leaves a binary octic over the local ring
with reduction \(2(t+4)D_7(t)\). Indeed the marked divisor is
étale over that ring and the vanishing conditions hold on its generic
fiber, hence along the divisor with the stated multiplicities.
The octic is separable and disjoint from the marked locus.
Frobenius at the indicated place gives the claimed permutation.
The last parameter remains at infinity since \(g_0=0\) was fixed.
\end{proof}

\subsection{A direct check at 11}\label{sec:eleven}

For independence from the order bound, we give a second proof
of \eqref{eleven} using the same branch data.
Work on \(\widehat S\) before contracting the six curves.
The blowups of the marked points and the double cover give a
smooth proper model over the discrete valuation ring at the
chosen place. Indeed the centers are disjoint and étale over
the ring, and the strict transforms of the branch components
are relatively smooth and disjoint by the tangent and
discriminant tests, with two invertible in the ring.
Denote the geometric special fiber by \(Y\), and its fibration by
\(g:Y\to\PP^1\). The computation of \(p_g\) and \(\chi\) in
Proposition~\ref{surface} works in characteristic eleven and
gives \(H^1(Y,\OO_Y)=0\).

We claim \(H^0(Y,\Omega^1_Y)=0\). Wedge with the base differential
gives a map \(\Omega^1_Y\to\omega_{Y/\PP^1}\) whose values vanish
at the critical points. Write \(p:Y\to R\) for the special double
cover. Since \(K_R=-2H-2T+\sum E_j\), the projection formula gives
\[
 p_*\omega_{Y/\PP^1}
 =\OO_R(H+7T-\textstyle\sum E_j)
  \oplus\OO_R(-2H+\textstyle\sum E_j).
\]
The second summand has degree \(-2\) on a general ruling fiber,
so has no sections. Sections of the first are forms of bidegree
\((1,7)\) through the twelve marked points. Each contains the six
marked fibers and hence is \(h\) times a form of bidegree \((1,1)\).

Let \(u\) be a root of \(D_7\) over \(\F_{11}\). The double root
of \(Q(x,u)\) is
\[
                v=u^6+10u^5+7u^4+5u^2+6u+4 ,
\]
as follows by substitution into \(Q\) and \(Q_x\).
The vectors \(1,u,v,uv\) in the power basis of \(\F_{11}[u]\)
have minor \(2\) on the coefficients of \(1,u,u^2,u^4\).
Equivalently, evaluation of \(1,t,x,tx\) at the seven conjugate
points has rank four even over \(\overline{\F}_{11}\), since
the field extension is separable. These points are the images
of critical points and are away from the zeros of \(h\). Thus
the relative image of a global one-form vanishes. Over the
smooth part of the fibration it is therefore pulled back from
the base, by connectedness of the proper fibers. Restricting
along the section shows this base differential extends across
all parameters. It is zero on \(\PP^1\), proving the claim.

If \(11D=\operatorname{div}(a)\) on \(Y\), the form \(da/a\)
is regular, since locally \(a\) is a unit times an eleventh
power. Hence \(da=0\), and \(a\) is an eleventh power in the
function field over the perfect ground field. This proves
\(\Pic(Y)[11]=0\).

Finally any line bundle of order eleven on \(\widehat S_{\C}\)
descends to a finite extension of \(K\), by the
Kummer sequence and invariance of finite étale covers under
algebraically closed extension in characteristic zero.
It extends over a corresponding valuation ring by taking
the closure of a divisor on the regular model. Its eleventh
power is trivial there, since a vertical divisor is a multiple
of the integral special fiber. Its restriction to the geometric
special fiber is trivial by the preceding paragraph. After
extending the residue field if needed, cohomology and base change,
using \(H^1(Y,\OO_Y)=0\), lift a generating section of this trivial
bundle. Properness makes that section nowhere vanishing on the
model. Thus \(\Pic(\widehat S)[11]=0\), giving \eqref{eleven}
by Kummer and invariance under blowing up points.

\section{Monodromy at all finite levels}\label{app:monodromy}

For the pencil of Proposition~\ref{surface}, the section \(W\) marks
a Weierstrass point on every smooth fiber \(C\). We show that this
marking is the only restriction on the monodromy at finite levels.
Write \(J=\Jac(C)\) and put \(\Lambda=H_1(C,\Z)\) with its
intersection pairing.
Let \(\Gamma\) be the image of geometric monodromy over the
punctured base \(B^\circ\), and \(\Gamma_m\) its image modulo \(m\).
The five unmarked branch points give an action of \(S_5\)
on the two-torsion of the Jacobian by permuting even subsets.

\begin{thm}\label{mono}
For \(m\ge2\) the geometric congruence images are
\[
 \Gamma_m =
 \begin{cases}
   \Sp_4(\Z/m),&m\text{ odd},\\
   \{g\in\Sp_4(\Z/m):g\bmod 2\in S_5\},&m\text{ even}.
 \end{cases}
\]
The congruence closure has index six. We make no assertion about
the index of the discrete group in \(\Sp_4(\Z)\).
\end{thm}

\begin{proof}
Write \(T_v(s)x=x+s\langle x,v\rangle v\). The eight nontrivial
local monodromies are \(T_{v_i}(\pm1)\). Their powers give all
parameters \(s\) modulo every integer. By Lemmas~\ref{span} and~\ref{exterior},
over every prime field the \(v_i\) span the whole space, and the
graph joining nonorthogonal vectors is connected.

\emph{Level two.}
Let \(P_1,\ldots,P_5\) be the unmarked Weierstrass points.
The even subsets of these five points form a four-dimensional
binary vector space, with the map
\[
                  I\longmapsto\sum_{i\in I}(P_i-W)\in J[2].
\]
Each summand is killed by two. A two-element subset cannot give
zero since the canonical pencil \(|2W|\) contains no pair of
distinct branch points. The sum of all five differences is zero
since \(\operatorname{div}(y)=\sum_{i=1}^5P_i-5W\) in an odd-degree
model with \(W\) at infinity. Thus a four-element subset cannot give zero either.
This proves the identification.

The local monodromies at the eight simple collisions interchange
two of the five labels. The difference of such a transposition
from the identity has image spanned by the corresponding pair
vector. A disconnected graph of the eight transpositions on
the five labels would impose even parity in each connected
component and prevent these vectors from spanning. Hence those
transpositions generate \(S_5\). Its action is faithful and
transitive on the ten pair vectors.

\emph{Odd primes.}
Let \(V=\Lambda/p\Lambda\) with \(p\) odd. Consider all nonzero
vectors \(v\) such that \(T_v(s)\in\Gamma_p\) for every \(s\).
This set is stable under \(\Gamma_p\) and nonzero scaling.
For two nonorthogonal members the two one-parameter subgroups
generate the symplectic group on their plane, fixing its
perpendicular pointwise. Indeed these are the elementary
unipotent subgroups of \(\operatorname{SL}_2\).

Choose an edge of the graph and write \(V=A\perp B\), with \(A\)
the plane spanned by that edge. By connectivity and spanning
there is a generating vector \(a+b\) with nonzero parts in both
planes. Acting by \(\Sp(A)\) gives every \(u+b\), \(0\ne u\in A\).
There is a generating vector with projection \(b'\) independent
of \(b\). If its \(A\)-part is zero, apply a transvection along it
to \(a+b\) to obtain \(a+b+b'\). Renaming the second projection
if necessary, we have every \(u+b'\) as well.

For fixed \(u\ne0\) the directions \(u+b\) and \(-u\pm b'\)
are nonorthogonal, so the set also contains their sums.
The resulting \(b+b', b-b'\) pair to
\(-2\langle b,b'\rangle\ne0\). Thus \(\Sp(B)\) is present.
The two plane groups and the mixed direction now give every
nonzero vector in \(V\).

For completeness these transvections generate \(\Sp(V)\).
One sends \(x\) to \(y\) along \(y-x\) when their pairing is
nonzero. Otherwise one can go through a vector outside two
hyperplanes. After fixing a first vector \(e\), match its partner
\(f\) to \(f'\) inside the affine hyperplane
\(\langle e,z\rangle=1\). This uses directions perpendicular
to \(e\), since they are differences of points on the hyperplane.
If an intermediate point is needed, two forbidden proper affine
hyperplanes cannot cover it over an odd field. Continue on the
perpendicular plane.

\emph{Prime powers.}
The kernel from level \(p^{r+1}\) to \(p^r\) for \(r\ge1\)
consists of \(1+p^r D\) with \(D\) in the symplectic Lie algebra
over \(\F_p\). Multiplication adds the matrices \(D\).
The symplectic pairing identifies this Lie algebra with symmetric
bilinear forms. For \(T_v(p^r)\) the corresponding form is,
up to sign, the rank-one form with both factors
\(\langle\,\cdot\,,v\rangle\).

At odd primes conjugation supplies a lift of every nonzero
direction from one original transvection. Their forms span all
symmetric forms, using a basis and pairwise sums. At two the ten
pair vectors have exactly the same property. The four pairs
containing the fifth label form a basis and the remaining six
are their pairwise sums. Subtracting the diagonal contributions
gives every symmetric off-diagonal matrix, also in characteristic
two. Thus the full kernel occurs at each step.

For \(p^r\) exactly dividing \(m\), take a power of each
original transvection with exponent 1 modulo \(p^r\) and 0
modulo the other prime powers. Since \((T_v(1)-1)^2=0\),
these elements generate the image in the chosen factor alone.
This proves independence and the formula. The index follows
from \(|\Sp_4(\F_2)|=720\).
\end{proof}

\subsection*{Consequences}
The moving quintic is geometrically irreducible by the transitive
permutation action. Its normalization has genus zero by the degree
five map with eight simple ramification points. This also follows
from the arithmetic genus \(24\) and the six ordinary double and
six ordinary triple points.

The same plane argument gives Zariski density in the symplectic
group in characteristic zero. The graph is connected already
modulo two, and the Zariski closure contains the one-parameter
subgroup through each transvection. Finite-index subgroups are
still Zariski dense by connectedness. An endomorphism of the
geometric generic Jacobian spreads out over an open of a finite
cover of the base. Thus it acts on homology by an integral map
commuting with a finite-index subgroup, hence by an integer scalar.
Faithfulness of the homology action for a complex abelian variety
gives geometric generic endomorphism ring \(\Z\).

\section{The local family and its holomorphic automorphisms}\label{app:family}

We now vary the branch divisor and compare the resulting threefolds.
The smooth action of Theorem~\ref{main} persists throughout this
family, whereas the holomorphic automorphism group is finite.

\begin{thm}\label{family}
A normalized slice of marked branch configurations gives a
Kuranishi chart for \(X\). After shrinking the slice, distinct
parameters give nonisomorphic threefolds. The holomorphic
automorphism group of every member has order two, generated by
inversion on the smooth Jacobians.
\end{thm}

\begin{proof}
\emph{The slice.}
The 54 equations in 60 variables of Appendix~\ref{app:cert} have
Jacobian of rank 54 at the indicated lift. Thus the incidence
variety is smooth of dimension six there. The distinctness,
tangent and residual discriminant conditions remain true on a
neighborhood. Order the six parameters locally. Passing from
the monic factors and their interpolation polynomials to ordered
points is étale since the parameters are distinct. The diagonal
has identified the two projective lines. Fix three ordered
parameters and a nonzero coefficient of \(Q\) at their initial
values. A projectivity is determined by three distinct images,
and the coefficient fixes the scalar. This gives a smooth
two-dimensional slice \(D\).

\emph{Contraction in families.}
All blowups and double covers in the construction vary over
the slice. On each resulting \(\widehat S_d\) let
\(b_d:\widehat S_d\to S_d\) contract the six disjoint
ramification curves \(D_i\) over the marked fibers. We explain
why the contractions give a smooth family. Write \(C_d\) for
a fiber of the pencil downstairs. The proof of
Proposition~\ref{surface} applies to every member. The class
\(K_{S_d}\) is nef and is positive on the vertical components,
so \(K_{S_d}+C_d\) is ample by the surface criterion. The bundle
on \(\widehat S_d\) with class
\begin{equation}\label{contraction}
 K_{\widehat S_d}-\sum_i D_i+\widehat f_d^*\OO(1)
             =b_d^*(K_{S_d}+C_d)
\end{equation}
comes from a line bundle on the family, using its relative
canonical bundle.

Put \(A_d=6(K_{S_d}+C_d)\). The divisor \(5K_{S_d}+6C_d\) is
ample, has square greater than ten and intersects every curve
in degree at least five. Reider's theorem gives very ampleness
of \(A_d\). All positive powers have vanishing higher cohomology
by Kodaira vanishing. These groups are unchanged by the point
blowups. Thus the relative section algebra of the sixth power
in \eqref{contraction} has locally free pieces commuting with
base change. It is finitely generated. Indeed multiplication by
\(H^0(A_d)\) on \(H^0(nA_d)\) is surjective for \(n\ge3\)
by Castelnuovo--Mumford multiplication, using vanishing for
\((n-1)A_d,(n-2)A_d\). Nakayama gives the relative assertion.

Relative Proj is flat over \(D\) by localization of this flat
graded algebra and passage to the degree-zero summand on standard
charts. Its fibers are \(S_d\), so it is smooth over \(D\).
Evaluation gives the maps \(b_d\). The map to the base line
descends since the curves contracted in each fiber map to points.
Indeed the graph projects properly, quasi-finitely and birationally
onto a normal scheme. The section descends as well.

\emph{The Jacobian family.}
Use the relative Simpson space over \(\PP^1\times D\) as in
Proposition~\ref{jac}. One may work on an étale algebraic chart
before passing to the analytic germ. In the reduced closure of
the smooth Jacobians, every limit has rank one on every component,
by the same local freeness argument along a trait. Conversely all
the stable rank-one sheaves described there occur already in each
individual pencil. Thus the fiber over \(d\) has underlying
space \(X_d\), of dimension three. At every point the kernel of the
tangent map to \(D\) has dimension at most three by the fixed-pencil
tangent calculation, including at nonfree sheaves. The closure
is irreducible of dimension \(3+\dim D\). It follows that it
is smooth of this dimension and its map to \(D\) is submersive.
In particular the fibers are reduced. All members are diffeomorphic
by proper smooth local triviality, so the topology and the smooth
action persist.

\emph{Recovery of the pencils.}
After shrinking \(D\), the vanishings \(H^1(\OO)=H^2(\OO)=0\)
persist by semicontinuity. The exponential sequence then identifies
each Picard group with integral \(H^2\). As in Proposition~\ref{top}, the fiber and
theta classes form a basis. For \(H=a\Theta+bF\),
\[
             H^2F=2a^2,\qquad H^3=2a^3+6a^2 b .
\]
Thus \(F\) is the unique primitive effective square-zero class.
In turn \(\Theta\) is the unique integral class satisfying
\(H^2F=H^3=2\). Indeed \(a=-1\) would require \(b=2/3\).
The complete system \(|F|\) gives the pencil by connectedness
of the fibers. Also \(h^0(\Theta)=1\) for the theta line bundle,
by adjunction and \(p_g(S_d)=0\). Hence the surface and its
pencil are recovered intrinsically.

Suppress \(d\). With the notation \(p:\widehat S\to R\) and
\(H,T,E_j\) of the double cover in Section~\ref{sec:surface}, we have
\[
 p^*\bigl(6T-\textstyle\sum_j E_j\bigr)=2\sum_i D_i,\qquad
 b^*(K_S+C)=p^*H+\sum_i D_i .
\]
We have \(h^0(K_S+C)=2\), since
\(f_*\omega_{S/\PP^1}=\OO(1)^{\oplus2}\) and
\(K_S+C=K_{S/\PP^1}-C\). The moving part of its pullback gives
the \(x\)-pencil. The two pencils recover the degree-two function
field extension, hence its branch divisor up to separate
projectivities. The curve \(Q\) remains irreducible after
shrinking, since reducible forms constitute a closed set. Thus
the diagonal is the unique component of bidegree \((1,1)\), and
forces the two projectivities to be equal.

\emph{The marked set.}
At the chosen place the six parameters split over \(\F_{11^6}\).
Write \(U,V\) for the sets of roots of the cubic and quadratic
in \eqref{orbits}, and \(I=\{\infty\}\). For each pair \(e\) of
marked points let \(\lambda\) be a cross-ratio of the other four.
The quantity
\[
 j_e=\frac{(1-\lambda+\lambda^2)^3}{\lambda^2(1-\lambda)^2}
\]
is independent of the ordering, being invariant under
\(\lambda\mapsto1-\lambda\) and \(\lambda\mapsto1/\lambda\).
The following products group the fifteen pairs by the sets
containing their two points.
\[
\begin{array}{c|l}
\text{Pair type}&\prod_e (z-j_e)\ \text{in }\F_{11}[z]\\\hline
UU & z^3+z^2+z+2\\
VV & z+2\\
UI & z^3+7z^2+6z+10\\
VI & z^2+3z+9\\
UV & z^6+6z^5+5z^4+9z^3+5z^2+2z+2
\end{array}
\]
For example, omitting \(V\) leaves the cubic roots and infinity.
One may take \(\lambda=(u^{11}-u)/(u^{121}-u)\) with
\(u^3+7u^2+1=0\), giving \(j_e=9\).
For each row the pairs form one Frobenius orbit, so the product
is obtained from a single value and its successive eleventh powers.
The product of the five polynomials is coprime to its derivative.
Consequently all fifteen values are distinct. A projectivity
preserving the marked set must fix every pair and hence every point.
The same
conclusion follows over \(\C\), since every such projectivity
is defined by the three images and all determinants of distinct
marked points are units at the chosen place after extension.

For every nonidentity permutation \(\sigma\), the condition
that a projectivity send \(t_i(d)\) to \(t_{\sigma(i)}(e)\)
for all \(i\) is closed on \(D\times D\), again by the three
images. Each such locus misses the central pair. Shrinking
\(D\) makes all of them empty. An isomorphism \(X_d\simeq X_e\)
therefore respects the ordering, so the induced projectivity fixes
the three normalized parameters. It is the identity. The two
branch divisors coincide, including all marked points, and
the scalar of the quintic is fixed. Thus \(d=e\).

\emph{Conclusion.}
An automorphism acts trivially on both projective lines, so on the
theta surface it is the identity or the double-cover involution.
The latter preserves the six contracted curves and the section.
Its action on sheaves preserves the dualizing polarization and
the compactified Jacobian. On smooth Jacobians it gives inversion.
Conversely an automorphism fixing the theta surface pointwise
fixes zero on each smooth Jacobian and is a group automorphism.
The Abel curve generates the Jacobian, so this automorphism is
the identity.

The Kuranishi germ is smooth of dimension \(h^{2,1}=2\) by the
Bogomolov--Tian--Todorov theorem. The classifying map from \(D\)
is injective near the central point. It is finite as a germ by
the finite mapping theorem, since the central fiber is isolated.
Its image has full dimension and its generic degree is one in
characteristic zero. Normality of the target makes it an isomorphism.
\end{proof}

\section{Excluding horizontal curves off the theta divisor}\label{app:theta}

\begin{prop}\label{horizontal}
Every complete irreducible curve in \(X\) dominating the base meets
\(\Theta\).
\end{prop}

We finish the argument promised in Theorem~\ref{exceptional}.
On \(X\setminus\Theta\) we construct three regular functions.
On a horizontal complete curve in this open set their values
would be constant and would satisfy eight incompatible equations.

\subsection{Three functions on the complement}

Invert both coordinates on the original product. With \(x,T\)
denoting the new coordinates use
\[
 h(T)=T^6h_{\rm old}(1/T),\qquad
 Q_*(x,T)=-x^5T^7Q_{\rm old}(1/x,1/T),\qquad G=(x-T)Q_* .
\]
The equation becomes \(y^2=hG\) after scaling \(y\). The six
marked parameters \(a\) and their off-diagonal values \(b\)
are now finite. The parameter \(T=\infty\) is smooth. These
properties can be checked by reduction at eleven.

On a smooth fiber let \(\alpha(P)=\OO(W-P)\) as in
Proposition~\ref{jac}. We represent a general point by
\(-\alpha(P_1)-\alpha(P_2)=[P_1+P_2-2W]\), writing \(x_i,y_i\)
for the coordinates of \(P_i\). By Riemann--Roch this map from
\(\operatorname{Sym}^2 C\) is birational and contracts only
\(|2W|\). Since \(W\) is Weierstrass, inversion preserves the Abel
curve. Put
\[
 d=x_1+x_2,\qquad n=x_1x_2,\qquad
 \Delta=d^2-4n,\qquad B=n-Td+T^2 .
\]
Consider the space with ordered basis \(T^j,dT^j,nT^j\) in three
blocks with \(0\le j\le8\). For a polynomial \(L\) in the
coordinates \(T,d,n\), let \(J(L)\) list
\(L,L_d,L_n,L_T\) at the six triples
\((a,a+b,ab)\). These 24 conditions descend to the ground field.
On our 27-dimensional space take a basis \(L_0,L_1,L_2\) of the
kernel starting with \(L_0=hB\). For \(G=\sum_{i=0}^6 g_i(T)x^i\)
put
\[
 P_0=\sum_{i\ {\rm even}}2g_i n^{i/2}
       +\sum_{i\ {\rm odd}}g_i d\,n^{(i-1)/2}.
\]
Choose \(L\) in the same space so that \(P=P_0+\Delta L\)
satisfies \(J(P)=0\). We give the ranks justifying these choices
below. On the diagonal \(x_1=x_2=x\) one has \(P=2G(x,T)\).

\begin{lem}
The following functions have poles bounded by \(2\Theta\).
\begin{equation}\label{functions}
 z_1=L_1/L_0,\qquad z_2=L_2/L_0,\qquad
 w=\frac{hP-2y_1y_2}{h\Delta L_0}.
\end{equation}
\end{lem}

\begin{proof}
Normality reduces this to divisorial valuations. On the general
fiber \(B=(x_1-T)(x_2-T)\) gives at most a double pole on the
theta divisor since \(W\) is a branch point. At \(x_i=\infty\)
the degree of the denominator in that variable bounds the growth
of the numerator, since \(y_i\) has pole order at most three.
Along \(P_1=P_2\) the numerator of \(w\) vanishes to order at
least two by symmetry and the diagonal identity for \(P\).
The other component above \(x_1=x_2\) consists of hyperelliptic
pairs, and maps to zero in the Jacobian.

At finite unmarked parameters, general pairs of smooth points
give a dense set in the Jacobian, including the integral nodal
case. Indeed a general degree-two line bundle has a unique
effective divisor by Riemann--Roch. Divisors containing the node
form a proper subset, since their normalization pullbacks must
contain both preimages of the node. No denominator vanishes
generically there. At \(T=\infty\), the \(L_i,P\) have \(T\)-degree
at most eight, \(h\) has degree six, \(y_i\) grows at most as
\(T^7\), and \(L_0\) has degree eight for general points.

At a separating parameter \(a\), choose a general point of each
elliptic component. The map \(-\alpha(P_1)-\alpha(P_2)\) on
the relative product of the smooth loci dominates the special
Jacobian since the components map to translates of its two factors.
The divisor of such pairs and the target fiber are both reduced,
with the same local parameter \(T-a\). Thus the order along the
target fiber can be read off at a general such pair. With \(\delta=T-a\), the two blowup charts give
\(x_1=a+O(\delta),\ x_2=b+O(\delta)\). For general choices
\(x_1-T\) and \(h\) have order one, while \(\Delta\) is a unit.
Each \(y_i\) has order two from the ordinary quadruple points of
the branch divisor. The jet conditions give order at least two
for \(L_i,P\). Hence \(L_0\) has order exactly two and the
numerator of \(w\) has order at least three. This proves regularity
there. All vertical fibers of \(\pi\) are irreducible, completing
the checks.
\end{proof}

\subsection{The eight quartics}

Homogenize \((1,d,n)\) to \((p,u,v)\) and write \(D=u^2-4pv\).
Let \(\mathcal P\) be the degree-three homogenization of \(P\).
Let \(\mathcal G\) be the degree-six homogenization of
\(G(x_1,T)G(x_2,T)\) expressed in \(d,n\). The polynomial
\(\mathcal P^2-4\mathcal G\) is divisible by \(D\) since it
vanishes on the diagonal conic. Write \(M(T)\) for the coefficient
matrix of \(L_0,L_1,L_2\) in the basis \(1,d,n\). For each
parameter at which \(M\) is invertible, substitute
\((p,u,v)^t=M(T)^{-1}(z_0,z_1,z_2)^t\) in the quartic
\begin{equation}\label{quartics}
 K_T=\frac{\mathcal P^2-4\mathcal G}{D}-2w\mathcal P+w^2 D .
\end{equation}
Indeed \(M(T)^{-1}(1,z_1,z_2)^t=(1,d,n)^t/L_0\), so on the
dense open set of general pairs, homogeneity and \eqref{functions}
give
\[
 \Delta L_0^4 K_T(1,z_1,z_2,w)
  =(P-w\Delta L_0)^2-4G(x_1,T)G(x_2,T)=0 .
\]
After cancellation the quartic identity extends by regularity to
all of \(X\setminus\Theta\) over finite \(T\) with \(\det M(T)\ne0\).
On a complete curve disjoint from \(\Theta\) the three functions are
constant. If the curve is horizontal it meets every such fiber, so
these constants satisfy all the quartics, even if the curve misses
the chart of general pairs.

\begin{proof}[Proof of Proposition~\ref{horizontal}]
It remains to exclude these simultaneous solutions. Use the
three orbits of \eqref{orbits} in order. For each orbit expand
each of the four jet values in the old base power basis before
passing to the next jet. The first 24 columns of the matrices
for \(L\mapsto J(L)\) and \(L\mapsto J(\Delta L)\) have
determinants 6 and 8 modulo 11. This justifies all choices over
the local ring. For \(L_1,L_2\) prescribe the last three
coefficients to be \((0,1,0),(0,0,1)\). Use zeros for the
correction to \(P_0\). For \(L_0\) the last three reduce to
\((2,0,0)\). The evaluations are
\[
\begin{array}{c|rrrrrrrr}
 T &1&2&3&4&5&6&7&9\\\hline
 \det M(T)\bmod 11&9&4&5&9&1&1&4&5 .
\end{array}
\]
All eight parameters are smooth.

For each \(T\) the coefficients of \(K_T\) can be obtained by
interpolation. In the coordinates \(M(T)(1,d,n)^t\) the coefficients
of \(w^2,w,1\) are respectively
\[
 \Delta,\qquad -2P,\qquad
 \frac{P^2-4G(x_1,T)G(x_2,T)}{\Delta}.
\]
For \(r=2,3,4\) evaluate the coefficient of \(w^{4-r}\) at the
\(\binom{r+2}{2}\) unordered pairs of distinct elements of
\(\{0,\ldots,r+1\}\). These values determine the ternary form of
degree \(r\). Indeed its pullback has degree at most \(r\) in
each \(x_i\). Fixing the first label leaves \(r+1\) possible
second labels, so interpolation in the second variable and then
in the first proves uniqueness.

Multiply each quartic by the ten quadratic monomials in
\(z_0,z_1,z_2,w\). All products have \(w\)-degree at most four.
There are \(\binom93-4=80\) sextic monomials with this property.
Let \(N\) be the matrix whose rows are the coefficients of these
products, ordered first by the displayed values of \(T\) and then
by the quadratic monomial. For both monomial lists use increasing
lexicographic order of the triples of exponents of \(z_0,z_1,z_2\).
With the signed pivot products of \eqref{pivots}, reduction gives
\[
\begin{array}{c|rrrrrrrr}
j&10&20&30&40&50&60&70&80\\\hline
D_j(N)&6&10&3&10&3&2&3&7
\end{array}
\]
In particular \(\det N\equiv7\pmod{11}\). All coefficients are
integral at the chosen place since the determinants used in the
changes of coordinates are units. Thus the products span the
entire indicated space in characteristic zero. Their span contains
\(z_0^6\), ruling out a common solution with \(z_0=1\).
This proves the proposition.
\end{proof}

\section*{Disclosure}
A generative AI tool (AI) assisted in developing the construction,
formulating and proving the obstructions, writing the verification
programs, and drafting and revising the manuscript.


\clearpage
\begin{thebibliography}{99}
\setlength{\itemsep}{1.7pt}
\bibitem{AB}
M.~F. Atiyah and R.~Bott, \emph{The moment map and equivariant
cohomology}, Topology \textbf{23} (1984), 1--28.
See also \href{https://www.math.toronto.edu/~jeffrey/mat1312/notesdriver1312.pdf}{L.~Jeffrey, lecture notes}, Thm.~8.49.

\bibitem{BHPV}
W.~P. Barth, K.~Hulek, C.~A.~M. Peters and A.~Van de Ven,
\emph{Compact Complex Surfaces}, second edition, Ergebnisse der
Mathematik und ihrer Grenzgebiete, vol.~4, Springer, 2004.

\bibitem{BK}
R.~I. Baykur and M.~Korkmaz, \emph{Small Lefschetz fibrations
and exotic 4-manifolds}, \arx{1510.00089}.

\bibitem{BL}
J.~Blanc and S.~Lamy, \emph{Weak Fano threefolds obtained by
blowing-up a space curve and construction of Sarkisov links},
Proc. Lond. Math. Soc. (3) \textbf{105} (2012), 1047--1075.
\arx{1106.3716}.

\bibitem{Bredon}
G.~E. Bredon, \emph{Introduction to Compact Transformation Groups},
Pure and Applied Mathematics, vol.~46, Academic Press, 1972.

\bibitem{BV}
M.~Brion and M.~Vergne, \emph{On the localization theorem in
equivariant cohomology}, \arx{dg-ga/9711003}.

\bibitem{CMP}
A.~Calabri, M.~Mendes Lopes and R.~Pardini,
\emph{Involutions on numerical Campedelli surfaces},
Tohoku Math. J. (2) \textbf{60} (2008), 1--22.
\arx{math/0511391}.

\bibitem{CCE}
L.~Caporaso, J.~Coelho and E.~Esteves,
\emph{Abel maps of Gorenstein curves}, \arx{0712.1457}.

\bibitem{CMKV}
S.~Casalaina-Martin, J.~L. Kass and F.~Viviani,
\emph{The local structure of compactified Jacobians}, \arx{1107.4166}.

\bibitem{Atiyah}
I.~A. Cheltsov and Y.~A. Rubinstein, \emph{On flops and canonical
metrics}, \arx{1508.04634}.

\bibitem{CHNP}
A.~Corti, M.~Haskins, J.~Nordstr\"om and T.~Pacini,
\emph{Asymptotically cylindrical Calabi--Yau 3-folds from weak
Fano 3-folds}, \arx{1206.2277}.

\bibitem{DWW}
X.~Dai, X.~Wang and G.~Wei,
\emph{On the stability of Riemannian manifold with parallel spinors},
Invent. Math. \textbf{161} (2005), 151--176.
\href{https://doi.org/10.1007/s00222-004-0424-x}{DOI 10.1007/s00222-004-0424-x}.

\bibitem{Endo}
H.~Endo, \emph{Meyer's signature cocycle and hyperelliptic
fibrations}, Math. Ann. \textbf{316} (2000), 237--257.
\href{https://doi.org/10.1007/s002080050012}{DOI 10.1007/s002080050012}.

\bibitem{Han}
F.~Han, P.~Li, K.~Liu and Y.~Shen,
\emph{Compact Lie group actions on Calabi--Yau and canonically
polarized manifolds}, \arx{2612.03214}.

\bibitem{Hitchin}
N.~Hitchin, \emph{Harmonic spinors},
Adv. Math. \textbf{14} (1974), 1--55.
\href{https://doi.org/10.1016/0001-8708(74)90021-8}{DOI 10.1016/0001-8708(74)90021-8}.

\bibitem{LawsonYau}
H.~B. Lawson, Jr. and S.-T.~Yau,
\emph{Scalar curvature, non-abelian group actions, and the degree
of symmetry of exotic spheres}, Comment. Math. Helv.
\textbf{49} (1974), 232--244.
\href{https://doi.org/10.1007/BF02566731}{DOI 10.1007/BF02566731}.

\bibitem{Mendes}
M.~Mendes Lopes and R.~Pardini,
\emph{Numerical Campedelli surfaces with fundamental group of order 9},
J. Eur. Math. Soc. \textbf{10} (2008), 457--476.
\arx{math/0602633}.

\bibitem{Milne}
J.~S. Milne, \emph{Jacobian varieties}, in Arithmetic Geometry,
Springer, 1986, 167--212.
\href{https://www.jmilne.org/math/articles/1986c.pdf}{Online text}.

\bibitem{Milnor}
J.~Milnor, \emph{Morse Theory}, Annals of Mathematics Studies
\textbf{51}, Princeton University Press, 1963.

\bibitem{Sawon}
J.~Sawon, \emph{On Lagrangian fibrations by Jacobians I},
\arx{0803.1186}.

\bibitem{Simpson}
C.~T. Simpson, \emph{Moduli of representations of the fundamental
group of a smooth projective variety I}, Publ. Math. IHÉS
\textbf{79} (1994), 47--129.
\href{https://www.numdam.org/item/PMIHES_1994__79__47_0/}{NUMDAM}.

\bibitem{Stolz}
S.~Stolz, \emph{Simply connected manifolds of positive scalar curvature},
Ann. of Math. (2) \textbf{136} (1992), 511--540.
\href{https://doi.org/10.2307/2946598}{DOI 10.2307/2946598}.

\bibitem{Wall}
C.~T.~C. Wall, \emph{Classification problems in differential topology.
V. On certain 6-manifolds}, Invent. Math. \textbf{1} (1966), 355--374.
\href{https://doi.org/10.1007/BF01389738}{DOI 10.1007/BF01389738}.
Corrigendum, Invent. Math. \textbf{2} (1967), 306.

\bibitem{Weng}
L.~Weng, \href{https://www.sciengine.com/doi/pdf/7ef7f40465594462926bb9b9f39ded89}{\emph{Surfaces of general-type with \(\chi(\OO_S)=1\)
and fibrations of genus two (III)}}, Science in China Ser.~A
\textbf{33} (1990), no.~8, 920--922.

\bibitem{Wiemeler}
M.~Wiemeler, \emph{Circle actions and scalar curvature},
\arx{1305.2288}.

\end{thebibliography}
\end{document}